\documentclass[11pt]{article}
\usepackage[T1]{fontenc}
\usepackage{lmodern}
\usepackage[a4paper,margin=1in]{geometry}
\usepackage{amsmath,amssymb,amsthm}
\usepackage{microtype}
\usepackage{tikz}
\usetikzlibrary{arrows.meta,decorations.pathreplacing}
\usepackage[hidelinks]{hyperref}

\DeclareMathOperator{\lpt}{lpt}
\DeclareMathOperator{\lct}{lct}
\newtheorem{theorem}{Theorem}[section]
\newtheorem{lemma}[theorem]{Lemma}
\newtheorem{observation}[theorem]{Observation}
\newtheorem{conjecture}[theorem]{Conjecture}
\newtheorem{question}{Question}
\newtheorem*{claim}{Claim}
\theoremstyle{definition}
\newtheorem{construction}[theorem]{Construction}
\newtheorem{definition}[theorem]{Definition}

\newcommand{\termname}[1]{\textnormal{\bfseries #1}}
\newenvironment{constructionitems}{%
  \begin{list}{\normalfont\small\textbullet}{%
    \setlength{\leftmargin}{1.55em}%
    \setlength{\labelwidth}{1em}%
    \setlength{\labelsep}{.55em}%
    \setlength{\itemindent}{0pt}%
    \setlength{\parsep}{0pt}%
    \setlength{\partopsep}{0pt}%
    \setlength{\topsep}{4pt plus 1pt minus 1pt}%
    \setlength{\itemsep}{3pt plus 1pt minus 1pt}%
  }}{\end{list}}

\hypersetup{
  pdftitle={Logarithmic lower bound for longest path transversals},
  pdfauthor={Yanmohan Wang and Ziyuan Zhao},
  pdfsubject={Longest paths and cycles in highly connected graphs}
}

\colorlet{ink}{black}
\definecolor{accent}{RGB}{19,83,151}
\newcommand{\pairpoint}[1]{%
  \fill[accent] #1 ++(-2.08pt,-2.08pt) rectangle ++(4.16pt,4.16pt);%
}
\newcommand{\ord}[1]{\lvert V(#1)\rvert}
\newcommand{\Obs}[1]{Observation~\ref{#1}}
\newcommand{\Thm}[1]{Theorem~\ref{#1}}
\newcommand{\Lem}[1]{Lemma~\ref{#1}}
\newcommand{\Def}[1]{Definition~\ref{#1}}
\newcommand{\Sec}[1]{Section~\ref{#1}}
\DeclareRobustCommand{\Fig}[1]{\hyperlink{top-#1}{Figure~\ref*{#1}}}
\newcommand{\figureanchor}[1]{%
  \node[overlay,anchor=south west,inner sep=0pt,outer sep=0pt]
    at ([yshift=5pt]current bounding box.north west) {\hypertarget{top-#1}{}};%
}

\newcommand{\Tab}[1]{Table~\ref{#1}}
\newcommand{\Cons}[1]{Construction~\ref{#1}}
\newcommand{\proofdestination}[1]{\leavevmode\raisebox{\baselineskip}[0pt][0pt]{\hypertarget{#1}{}}}
\newcommand{\finddef}[3][3]{\proofdestination{def-#2}\pdfbookmark[#1]{#3}{bm-def-#2}}
\newcommand{\lateproof}[2]{\proofdestination{proof-#1}\pdfbookmark[3]{Proof of #2}{bm-proof-#1}}

\newcommand{\BijMiniH}[2]{%
  \begin{scope}[shift={(#1,0)}]
    \draw[ink,line width=.65pt] (-1.075,.218)--(-.64,.218)
        (-.333,-.218)--(-.152,.218)
        (.155,-.218)--(.329,.218)
        (.636,-.218)--(1.075,-.218);
    \foreach \x in {-.64,-.152,.329}{
       \draw[ink,line width=.65pt] (\x,-.218) rectangle ({\x+.307},.218);
       \draw[ink,line width=.65pt] (\x,0)--({\x+.307},0);
    }
    \fill[ink] (-1.075,.218) circle(1.28pt);
    \fill[ink] (1.075,-.218) circle(1.28pt);
    \node at (0,-.605) {$H_{#2}$};
  \end{scope}}
\newcommand{\BijMiniP}[2]{%
  \begin{scope}[shift={(#1,0)}]
    \draw[ink,line width=.78pt] (-.54,0)--(.54,0);
    \foreach \x in {-.54,-.18,.18,.54} \fill[ink] (\x,0) circle(1.63pt);
    \node at (0,-.605) {$P_{#2}$};
  \end{scope}}
\newcommand{\BijClique}[1]{%
  \foreach \a in {0,...,5}
    \coordinate (zz\a) at ({#1+.47*cos(60*\a)},{.47*sin(60*\a)});
  \foreach \a in {1,...,5}{
    \foreach \b in {1,...,\a}{
      \pgfmathtruncatemacro{\prevz}{\b-1}
      \draw[ink,line width=.47pt] (zz\a)--(zz\prevz);
    }
  }
  \foreach \a in {0,...,5}\fill[ink] (zz\a) circle(1.48pt);}

\newcommand{\BijChain}[1]{%
  \begin{scope}[line cap=round,line join=round,font=\small]
  \ifcase#1
    \def\rail{ink}\def\chain{ink}\def\turn{ink}
  \or
    \def\rail{ink}\def\chain{ink}\def\turn{ink!24}
  \or
    \def\rail{ink}\def\chain{ink!24}\def\turn{ink}
  \fi
  \def\BijRail##1##2##3##4{%
    \begin{scope}[shift={(##1,##2)}]
      \draw[\rail,line width=.85pt] (0,0)--(2.20,0);
      \foreach \stepno in {0,...,##4}
        \fill[ink] ({2.20*\stepno/##4},0) circle (1.58pt);
      \ifnum#1>0
        \begin{scope}[shift={({2.20*2.5/##4},0)},xscale=##3]
          \fill[ink] (-.077,.071)--(.084,0)--(-.077,-.071)--cycle;
        \end{scope}
      \fi
    \end{scope}}
  \draw[\chain,line width=.82pt] (2.20,.47)--(3.10,.47)
      (5.30,-.47)--(6.48,.47) (8.68,-.47)--(9.86,.47)
      (12.06,-.47)--(12.96,-.47);
  \ifnum#1=1
    \foreach \midpt in {5.89,9.27}{
      \begin{scope}[shift={(\midpt,0)},rotate=38.55]
        \fill[ink] (-.09,.078)--(.09,0)--(-.09,-.078)--cycle;
      \end{scope}
    }
  \fi
  \ifnum#1=2
    \def\enddir{-1}
    \draw[ink,fill=white,line width=.68pt] (2.65,.47) circle (1.96pt);
    \draw[ink,line width=.85pt,rounded corners=4pt]
      (0,.47)--(0,-1.63)--(15.16,-1.63)--(15.16,-.47);
    \foreach \xx/\ind in {.68/1,2.85/2,5.02/3,7.19/4,9.36/5,14.48/6}{
      \fill[ink] (\xx,-1.63) circle (1.8pt);
      \node[below,inner sep=3.4pt] at (\xx,-1.63) {$z_{\ind}$};
    }
    \foreach \xx/\ind in {1.765/1,3.935/2,6.105/3,8.275/4}
      \node[text=ink,fill=white,inner sep=1.8pt] at (\xx,-1.63) {$P_{\ind}$};
    \node[fill=white,text=ink,inner sep=1.8pt] at (11.92,-1.63)
      {path through $H_j$ in (a)};
    \foreach \xx in {1.09,3.26,5.43,7.60,9.81,14.01}
      \fill[ink] ({\xx-.085},-1.55)--({\xx+.085},-1.63)--({\xx-.085},-1.71)--cycle;
  \else
    \def\enddir{1}
    \fill[ink] (2.65,.47) circle (1.58pt);
  \fi
  \ifnum#1=1
    \node[above,inner sep=1.8pt] at (2.65,.47) {$w_j$};
  \else
    \ifnum#1=0
      \node[above,inner sep=3.4pt] at (2.65,.47) {$w$};
    \else
      \node[above,inner sep=3.4pt] at (2.65,.47) {$w_i$};
    \fi
  \fi
  \BijRail{0}{.47}{\enddir}{4}
  \BijRail{12.96}{-.47}{\enddir}{4}
  \foreach \xx/\vis in {3.10/2,6.48/3,9.86/4}{
    \begin{scope}[shift={(\xx,0)}]
      \draw[\chain,line width=.88pt] (0,0)--(0,-.47) (2.20,.47)--(2.20,0);
      \draw[\turn,line width=.88pt] (0,.47)--(0,0) (2.20,0)--(2.20,-.47);
      \ifnum#1=2
        \node[below,inner sep=3pt] at (0,-.47) {$a_{\vis}$};
        \node[above,inner sep=3pt] at (2.20,.47) {$b_{\vis}$};
      \fi
      \BijRail{0}{.47}{1}{5}
      \BijRail{0}{0}{-1}{5}
      \BijRail{0}{-.47}{1}{5}
      \ifnum#1=2
        \pairpoint{(0,-.47)}\pairpoint{(2.20,.47)}
      \fi
    \end{scope}
  }
  \ifnum#1=2
    \pairpoint{(2.20,.47)}\pairpoint{(12.96,-.47)}
    \node[above,inner sep=3pt] at (2.20,.47) {$a_1$};
    \node[below,inner sep=3pt] at (12.96,-.47) {$b_1$};
  \fi
  \end{scope}%
}

\begin{document}

\begingroup
\renewcommand{\thefootnote}{\fnsymbol{footnote}}
\begin{center}
  {\Large\bfseries Logarithmic lower bound for longest path transversals\par}
  \vspace{1.2em}
  {\large Yanmohan Wang\footnote{\raggedright
    Institute for Interdisciplinary Information Sciences, Tsinghua University,
    Beijing 100084, China.
    \href{mailto:wymh25@mails.tsinghua.edu.cn}{\texttt{wymh25@mails.tsinghua.edu.cn}}.}
   \quad and \quad Ziyuan Zhao\footnote{\raggedright
    School of Mathematical Sciences, University of Science and Technology of China,
    Hefei, Anhui 230026, China.
    \href{mailto:zyzhao2024@mail.ustc.edu.cn}{\texttt{zyzhao2024@mail.ustc.edu.cn}}.
    Research supported by the Innovation Program for Quantum Science and Technology (2021ZD0302902).}\par}
\end{center}
\endgroup
\setcounter{footnote}{0}
\vspace{0.5em}

\begin{abstract}
For each fixed positive integer $r$, we construct arbitrarily large $r$-connected graphs on $n$ vertices in which every vertex set meeting all longest paths or all longest cycles has size $\Omega(\log n)$. This gives a negative answer to a question of Walther and Zamfirescu in a strong form.
\end{abstract}

\section{Introduction}

In 1966, Gallai~\cite[p.~362]{Tihany} asked whether every connected graph has a vertex common to all its longest paths. Three years later, Walther~\cite{Walther} gave a planar counterexample on $25$ vertices. Two vertices, however, suffice to meet all the longest paths in his graph, and Walther went on to ask how many vertices are needed in general. In 1972, Zamfirescu~\cite{Zam72} considered the corresponding problems for longest paths and cycles in graphs of prescribed connectivity.

In a graph $G$, \emph{longest path transversals} and \emph{longest cycle transversals} are sets of vertices meeting every longest path and every longest cycle, respectively. We write $\lpt(G)$ and $\lct(G)$ for the minimum sizes of these two sets in $G$. Using this notation, the question posed by Walther and Zamfirescu can be formulated as follows.

\begin{question}
Is there an absolute constant $c$ such that $\lpt(G)\le c$ for every connected graph $G$ and $\lct(G)\le c$ for every $2$-connected graph $G$?
\end{question}

For over fifty years, the largest known value of $\lpt(G)$ among connected graphs $G$ was $3$. In 1974, Gr\"unbaum~\cite{Grunbaum} constructed such a graph by starting with $K_4$ and twice replacing every vertex by a copy of the Petersen graph with one vertex deleted. The resulting graph has connectivity three. Until very recently, it was not even known whether there was a $4$-connected graph $G$ with $\lpt(G)>1$. Jooken~\cite[Theorem~4]{Jooken} has now constructed graphs with $\lpt=2$ and arbitrarily high connectivity.

A further motivation for studying $\lpt$ comes from its connection with a well-known conjecture of Lov\'asz~\cite{Lovasz}, which asks whether every connected vertex-transitive graph has a Hamilton path. Let $G$ be a connected vertex-transitive graph on $n\ge3$ vertices and let $p$ be the number of vertices in a longest path. By symmetry, each vertex lies on a fraction $p/n$ of all longest paths. Thus $\lpt(G)=1$ if and only if $p=n$. In other words, for connected vertex-transitive graphs, an affirmative answer to Gallai's question is equivalent to Lov\'asz's conjecture.

Our main result gives a strong negative answer to Question~1.

\begin{theorem}\label{th:lower}
\pdfbookmark[2]{Theorem \thetheorem. Logarithmic lower bounds}{bm-lower}%
For every positive integer $r$ there is a constant $c_r>0$ such that there are arbitrarily large $r$-connected graphs $G$ with
\[
              \lpt(G)\ge c_r\log |V(G)|
      \qquad\text{and}\qquad
              \lct(G)\ge c_r\log |V(G)|.
\]
\end{theorem}

Unlike Gr\"unbaum's construction, ours combines explicit and probabilistic methods. To be more precise, we first construct an explicit $r$-connected graph and take disjoint copies of it. We then use a probabilistic argument to establish the existence of an auxiliary graph that specifies how to join these copies by adding vertices and edges.
We discuss further properties of our construction and related questions at the end of the paper.

\section{Reduction and proof outline}\label{sec:idea}

All graphs are finite, simple and undirected unless specified otherwise. The order of a graph is its number of vertices. The length of a path, a cycle or a walk is the number of its edges. In a walk, each edge is counted as many times as it is traversed. An \termname{\boldmath$(a,b)$-path} is a path with ends $a$ and $b$. Unless otherwise stated, disjoint subgraphs are vertex-disjoint. All logarithms are natural.
For a positive integer $m$, write $[m]=\{1,\ldots,m\}$. For a set $X$, let $\binom X2$ denote the set of its two-element subsets. We write $ij$ for the unordered pair $\{i,j\}$ of distinct indices $i$ and $j$.

We reduce the proof of \Thm{th:lower} to the following stronger statement.

\begin{theorem}\label{th:target}
\pdfbookmark[2]{Theorem \thetheorem. Avoiding prescribed vertex sets}{bm-target}%
For each integer $r\ge2$ there is a constant $C_r>0$ such that for every sufficiently large integer $k$ there is an $r$-connected graph $G$ of order at most $\exp(C_rk)$ with the following property. For some integer $m>2k$, the vertex set of $G$ has a partition into sets $V_{ij}$, one for each pair $ij\in\binom{[m]}2$. For every $X\subseteq[m]$ of size $2k$, there exist a longest path and a longest cycle of $G$, each disjoint from every $V_{ij}$ with $i,j\in X$.
\end{theorem}

\begin{proof}[\normalfont\textbf{Proof of \Thm{th:lower}, assuming \Thm{th:target}.}]
\pdfbookmark[2]{Proof of Theorem \ref*{th:lower}, assuming Theorem \ref*{th:target}}{bm-proof-lower}%
It suffices to consider $r\ge2$. For each sufficiently large $k$, take $G$ and its partition as in \Thm{th:target}. Let $Y$ be a set of at most $k$ vertices of $G$. The pairs $ij$ for which $V_{ij}$ meets $Y$ involve at most $2k$ indices. Choose a set $X\subseteq[m]$ of size $2k$ containing all these indices. By \Thm{th:target}, $G$ has a longest path and a longest cycle, both disjoint from every $V_{ij}$ with $i,j\in X$ and hence from $Y$. Thus
\[
           \min\{\lpt(G),\lct(G)\}>k\ge C_r^{-1}\log |V(G)|.
\]
This gives the construction.
\end{proof}

We first explain how the cycles in \Thm{th:target} can avoid different sets $V_{ij}$ while having the same length. Inside each $V_{ij}$ we place a copy $B_{ij}$ of a fixed graph on $W$ vertices. For each $i\in[m]$ we construct a cycle through precisely the $m-1$ copies $B_{ij}$ with $j\ne i$.

Given $X\subsetneq[m]$, select the indices outside $X$. If $i$ and $j$ are both selected, their cycles share just one copy, $B_{ij}$. Inside it we can reroute their paths so that they are disjoint and cover all but two vertices. Exchanging two of their ends joins the cycles without changing the set of vertices covered.

Fix a selected index $i$ and make this exchange in $B_{ij}$ for every other selected index $j$. This gives a single cycle $C_X$ avoiding precisely the sets $V_{ij}$ with $i,j\in X$.

\begin{table}[!htb]
\centering
\renewcommand{\arraystretch}{1.18}
\begin{tabular}{cc}
\hline
Selected indices in $\{i,j\}$ & Vertices of $C_X$ in $B_{ij}$\\
\hline
Neither & $0$\\
Exactly one & $W-1$\\
Both & $W-2$\\
\hline
\end{tabular}
\caption{\small The contribution of $B_{ij}$ to the length of $C_X$.}\label{tab:count}
\end{table}

By \Tab{tab:count}, omitting a single index $i$ from $[m]$ increases the length by $m-1$, since the cycle gains one vertex in each $B_{ij}$ and still meets every copy. In general, the length depends only on $|X|$. We choose $m$ so that it is greatest when $|X|=2k$.

To rule out longer cycles, we use an auxiliary graph $J$. Each copy $B_{ij}$ corresponds to a vertex $ij$ of $J$, and each edge between two copies gives an edge between the corresponding vertices. The cycle for each $i$ traces a closed walk in $J$ whose edges form a subgraph $A_i$.

Consider a cycle $Q$ in the graph formed by the copies and the edges between them. If $Q$ covers almost all of $B_{ij}$, it uses either all or none of the edges by which the cycle for $i$ enters and leaves $B_{ij}$. At two adjacent vertices of $A_i$ where this holds, the choices agree, since the same edge joins the two copies. Thus a change of choice requires a copy in which $Q$ leaves many vertices uncovered. The two conditions on $J$ in \Sec{sec:optimal} allow us to bound the number of additional copies that $Q$ can meet in terms of these losses.

For paths we attach two graphs to each of several copies. When $|X|=2k$, we delete a suitable edge of $C_X$ and extend the resulting path at both ends through two of these graphs, still avoiding the prescribed sets. We show that this operation can be reversed on any path at least as long. Removing two attached graphs leaves a path with adjacent ends, so the cycle bound applies.

In \Sec{sec:build} we construct $B_{ij}$ and study disjoint paths in it. In \Sec{sec:model} we introduce $J$ and its subgraphs $A_i$ and construct $G$, the cycles $C_X$ and the corresponding paths. In \Sec{sec:optimal} we give two conditions on $J$ under which $G$ is $r$-connected and these paths and cycles are longest for $|X|=2k$. In \Sec{sec:aux} we choose $J$ to satisfy both conditions and complete the \hyperlink{proof-target}{proof of Theorem~\ref*{th:target}}. \Sec{sec:last} concludes with further properties of the construction and bounds on both transversal numbers.

\section{The explicit construction of \texorpdfstring{$B_{ij}$}{Bij}}\label{sec:build}
Recall that the sets $V_{ij}$ in \Thm{th:target} form a
partition of $V(G)$.
We shall construct the graph $G$ in \Thm{th:target} from
pairwise disjoint isomorphic graphs $B_{ij}$, with
$V(B_{ij})\subseteq V_{ij}$ for each pair $ij$.
We retain the indices $i$ and $j$ to distinguish the two sets
of vertices through which $B_{ij}$ will be joined to other
copies in \Sec{sec:model}.

A cycle meeting both $B_{ij}$ and the rest of $G$ intersects $B_{ij}$ in a collection of disjoint paths. We study how the ends of these paths affect the number of vertices they can cover.

\subsection{The structure of \texorpdfstring{$B_{ij}$}{Bij}}\label{sec:chain}

We write $\sqcup$ for disjoint union. The \termname{join} $F_1\vee F_2$ of disjoint graphs $F_1,F_2$ is obtained from their union by adding every edge between $V(F_1)$ and $V(F_2)$.

\begin{construction}[The graph $B_{ij}$]\label{con:copy}
\pdfbookmark[3]{Construction \thetheorem. The graph Bij}{bm-copy-con}%
\proofdestination{def-copy}Fix integers $r\ge 2$ and $s\ge 4$ and two distinct indices
$i$ and $j$. Take the following pairwise disjoint graphs.
\begin{constructionitems}
\item A clique $K_{2r+2}$ with vertex set $Z_{ij}$.
\item Two copies $H_i,H_j$ of the graph $H$ specified in \Cons{con:chain} for these values of $r,s$.
\item Paths $P_1,\ldots,P_{2r}$ on $s$ vertices each.
\end{constructionitems}
We define $B_{ij}$ and its order $W$ by
\begin{equation}\label{eq:copy}
       B_{ij}=K_{2r+2}\vee\bigl(H_i\sqcup H_j\sqcup P_1\sqcup\cdots\sqcup P_{2r}\bigr),
       \qquad W=|V(B_{ij})|.
\end{equation}
\end{construction}

\Fig{fig:bij-structure}(a) illustrates~\eqref{eq:copy}.
We now describe the graph $H$ used in \Cons{con:copy}
and specify a set $S\subseteq V(H)$ whose copies will
be used to join the graphs $B_{ij}$ in \Sec{sec:replace}.

\begin{construction}[The graph $H$]\label{con:chain}
\pdfbookmark[3]{Construction \thetheorem. The graph H}{bm-chain-con}%
\proofdestination{def-chain}For integers $r\ge2$ and $s\ge4$ we construct $H$ as in \Fig{fig:bij-structure}(b).
\begin{constructionitems}
\item Take three disjoint horizontal paths with $s$ internal vertices each. On each side join the end of the middle path to the other two ends. This gives a theta graph whose four corners are the ends of the top and bottom paths.
\item Arrange $16r-1$ disjoint copies of this theta graph in a chain. Join the lower right corner of each copy to the upper left corner of the next by an edge.
\item Take two further disjoint paths of length $s$, one on each side of the chain. Call them the \termname{attached paths}. Join one end $a_1$ of the left path to the upper left corner of the first theta graph through a new vertex $w$. Join one end $b_1$ of the right path directly to the lower right corner of the last theta graph.
\item \proofdestination{def-points}For $2\le\ell\le 16r$ let $a_\ell,b_\ell$ be the lower left and upper right corners, respectively, of theta graph $\ell-1$ counting from the left. Put $S=\{a_\ell,b_\ell:1\le\ell\le 16r\}$.
\end{constructionitems}
For $\nu\in\{i,j\}$ write $S_\nu$ and $w_\nu$ for the copies of $S$ and $w$ in $H_\nu$. Thus $S_i$ and $S_j$ are disjoint sets of $32r$ vertices in $B_{ij}$. We retain the names $a_\ell,b_\ell$ within each copy.
\end{construction}

\begin{figure}[!htb]
\centering
\begin{tikzpicture}[x=1cm,y=1cm,font=\small,line cap=round,line join=round]
  \BijClique{.60}
  \node at (.60,-.68) {$K_6$};
  \node[text=ink,font=\Large] at (1.60,0) {$\vee$};
  \node[inner sep=0pt] at (2.115,.006) {$\biggl($};
  \node[inner sep=0pt] at (15.07,.006) {$\biggr)$};
  \BijMiniH{3.54}{i}
  \BijMiniP{5.92}{1}
  \BijMiniP{7.70}{2}
  \BijMiniP{9.48}{3}
  \BijMiniP{11.26}{4}
  \BijMiniH{13.64}{j}
  \foreach \x in {5.00,6.81,8.59,10.37,12.18}
      \node[inner sep=0pt,font=\normalsize] at (\x,0) {$\sqcup$};
  \node at (7.58,-1.42) {(a) The graph $B_{ij}$ for $r=2$ and $s=4$.};
  \begin{scope}[shift={(0,-3.66)}]
    \BijChain{0}
    \foreach \xx/\yy/\ind in {2.20/.47/1,3.10/-.47/2,6.48/-.47/3,9.86/-.47/4}{
      \pairpoint{(\xx,\yy)}
      \node[below,inner sep=5pt] at (\xx,\yy) {$a_{\ind}$};
    }
    \foreach \xx/\yy/\ind in {12.96/-.47/1,5.30/.47/2,8.68/.47/3,12.06/.47/4}{
      \pairpoint{(\xx,\yy)}
      \node[above right,inner sep=3.4pt] at (\xx,\yy) {$b_{\ind}$};
    }
    \foreach \x/\lab in {0/{s},3.10/{s+1}}{
      \draw[ink!75,decorate,decoration={brace,amplitude=3pt}] (\x,.62)--({\x+2.2},.62)
        node[midway,above=3pt,text=ink] {$\lab$ edges};
    }
    \node at (7.58,-1.72) {(b) The graph $H$ and the vertices of $S$.};
  \end{scope}
  \figureanchor{fig:bij-structure}
\end{tikzpicture}
\caption{\small In (a) every vertex of $K_6$ is adjacent to all vertices in the six components in parentheses. In (b) squares mark $S$. Both drawings shorten the chain of $31$ theta graphs to three.}\label{fig:bij-structure}
\end{figure}

\begin{samepage}
The following lemma gives two ways of covering vertices
of $H$ by disjoint paths. We can cover all of $H$ by a
single path, or cover all but $w$ by disjoint paths so
that every vertex of $S$ is an end of one of them.

\begin{lemma}\label{lem:structure}
\pdfbookmark[3]{Lemma \thetheorem. Paths in H and H minus w}{bm-structure}%
For $H$ as in \Cons{con:chain} the following hold.
\begin{enumerate}\setlength\itemsep{1pt}
\item[\normalfont(i)] $H$ has a spanning path between its two vertices of degree one.
\item[\normalfont(ii)] In $H-w$ there are disjoint $(a_\ell,b_\ell)$-paths for $2\le\ell\le 16r$ which, together with the two attached paths, cover every vertex exactly once.
\end{enumerate}
\end{lemma}
\end{samepage}
\begin{proof}
The proof of these claims follows from Figure~\ref{fig:bij-structure}.
For \textup{(i)}, in each theta graph follow the top path to the right, the middle path back to the left and the bottom path to the right. Join the resulting paths along the chain and extend through $w$ and the two attached paths. For \textup{(ii)}, traverse each theta graph separately, following the bottom path to the right, the middle path back to the left and the top path to the right.
\end{proof}

In particular, $B_{ij}$ is Hamiltonian. By \Lem{lem:structure}\textup{(i)} each of the $2r+2$ components of $B_{ij}-Z_{ij}$ has a spanning path. The $2r+2$ vertices of $Z_{ij}$ join these paths in any cyclic order. We shall also need bounds on the order and connectivity of $B_{ij}$.

\begin{lemma}\label{lem:orders}
\pdfbookmark[3]{Lemma \thetheorem. Order and connectivity of Bij}{bm-orders}%
The graph $B_{ij}$ of \Cons{con:copy} is $r$-connected. Its order $W$ is even and satisfies $s\le W=O_r(s)$.
\end{lemma}
\begin{proof}
After fewer than $r$ vertex deletions a vertex of $Z_{ij}$ remains adjacent to every other remaining vertex. The clique has even order, and the components of $B_{ij}-Z_{ij}$ come in isomorphic pairs, so $W$ is even. Each $P_a$ has $s$ vertices, and $H$ consists of $16r-1$ theta graphs on $3(s+2)$ vertices each, two attached paths and the vertex $w$. This proves that $W=O_r(s)$.
\end{proof}

\subsection{Disjoint paths in \texorpdfstring{$B_{ij}$}{Bij}
with prescribed ends}\label{sec:pair}

This subsection is devoted to realising the vertex counts in
\Tab{tab:count}, with the additional requirement that two cycles
through $B_{ij}$ can be joined into a single cycle without
changing the set of vertices covered. \Fig{fig:orders} illustrates
the case in which the set of path ends is $S_i$.

\begin{figure}[!htb]
\centering
\begin{tikzpicture}[x=1cm,y=1cm,font=\small]
  \BijChain{1}
  \node at (7.58,-.99) {(a) A spanning path of $H_j$ through $w_j$.};
  \begin{scope}[shift={(0,-2.57)}]
    \BijChain{2}
    \node at (7.58,-2.47) {(b) Disjoint $(a_\ell,b_\ell)$-paths with ends in $S_i$.};
  \end{scope}
  \figureanchor{fig:orders}
\end{tikzpicture}
\caption{\small Disjoint paths in $B_{ij}$ with set of
ends $S_i$. As in \Fig{fig:bij-structure}, we take $r=2$
and $s=4$ and shorten the chain of theta graphs.
In (b), squares mark the path ends and the open circle
marks $w_i$, the only uncovered vertex.
The $(a_1,b_1)$-path passes through the six vertices
$z_1,\ldots,z_6$ of $Z_{ij}$ in order, following the
spanning path of $H_j$ shown in (a) between $z_5$ and $z_6$.
Grey edges are unused.}\label{fig:orders}
\end{figure}

\begin{lemma}\label{lem:local}
\pdfbookmark[3]{Lemma \thetheorem. Disjoint paths in Bij}{bm-local}%
\proofdestination{def-exchange}Let $\varnothing\ne I\subseteq\{i,j\}$.
For each $\nu\in I$ and $1\le\ell\le16r$, there is an
$(a_\ell,b_\ell)$-path in $B_{ij}$ with ends in $H_\nu$.
These paths can be chosen pairwise disjoint so that their
union contains $P_1,\ldots,P_{2r}$ and has exactly
$W-|I|$ vertices.
If $I=\{i,j\}$, the same holds with each $a_1$ joined
to the $b_1$ in the other copy of $H$.
\end{lemma}

\begin{proof}
For each $\nu\in I$, take the disjoint $(a_\ell,b_\ell)$-paths
for $2\le\ell\le16r$ given by \Lem{lem:structure}\textup{(ii)}.
Together with the two attached paths, they cover $H_\nu-w_\nu$.

Write $Z_{ij}=\{z_1,\ldots,z_{2r+2}\}$. By~\eqref{eq:copy},
we can form the path
\[
    R=z_1P_1z_2P_2\cdots z_{2r}P_{2r}z_{2r+1}.
\]

Suppose first that $I=\{i\}$, the case $I=\{j\}$ being
symmetric. By \Lem{lem:structure}\textup{(i)}, $H_j$ has a
spanning path $Q$. Starting at $a_1$ in $H_i$, we follow
the left attached path, then $R$, $Q$, $z_{2r+2}$ and
finally the right attached path of $H_i$ to $b_1$
(see \Fig{fig:orders}). The resulting paths cover all
vertices of $B_{ij}$ except $w_i$.

Now suppose that $I=\{i,j\}$. Pair the two copies of $a_1$
with the two copies of $b_1$ in either of the two possible
ways. For one pair, join the corresponding attached paths
through $R$. For the other pair, join them through the
remaining vertex $z_{2r+2}$. In either case the paths
cover all vertices of $B_{ij}$ except $w_i$ and $w_j$.
\end{proof}

In the notation of \Sec{sec:idea}, let $I=\{i,j\}\setminus X$.
By \Lem{lem:local}, we can cover $W-1$ vertices of $B_{ij}$
when $|I|=1$ and $W-2$ vertices with either pairing when
$|I|=2$. These are precisely the values of
\Tab{tab:count}.

\subsection{Restrictions on the ends of the paths}\label{sec:forced}
We now show that the non-zero entries of \Tab{tab:count} are
best possible for the corresponding sets of path ends. We also
show that if disjoint paths in $B_{ij}$ with ends in
$S_i\cup S_j\cup Z_{ij}$ cover more than $W-s$ vertices,
then their set of ends must be $S_i$, $S_j$ or $S_i\cup S_j$.

We first examine how the paths in each copy of $H$ connect to
the clique $Z_{ij}$. Let $F$ be a union of disjoint paths in
$B_{ij}$ with ends in $S_i\cup S_j\cup Z_{ij}$. For
$\nu\in\{i,j\}$, each path end of $F\cap H_\nu$ outside $S_\nu$
must be incident with an edge of $F$ to $Z_{ij}$. The following
lemma bounds the number of such ends from below and describes
the case of equality.

\begin{lemma}\label{lem:chain}
\pdfbookmark[3]{Lemma \thetheorem. Path ends outside S}{bm-chain-ends}%
Let $H$, $S$ and $w$ be as in \Cons{con:chain}.
Let $F$ be a union of disjoint paths in $H$ with
$|V(H)\setminus V(F)|<s$. Then the following statements hold.
\begin{enumerate}
    \item[\textup{(i)}] At least two path ends lie outside $S$.

    \item[\textup{(ii)}] If equality holds in \textup{(i)}, then
    one of the following holds.
    \begin{enumerate}
        \item[\textup{(a)}] No path end lies in $S$.
        \item[\textup{(b)}] Every vertex of $S$ has degree one
        in $F$ and $w\notin V(F)$.
    \end{enumerate}
\end{enumerate}
\end{lemma}

\begin{proof}
Let $P$ be either attached path and let $x$ be its end in $S$.
Since $P-x$ has $s$ vertices, some component of $F$ meets
$P-x$. As only one edge of $H$ joins $P-x$ to the rest of
$H$, this component has at least one end in $P-x$.
Applying this to both attached paths proves
\textup{(i)}.

\smallskip
For \textup{(ii)}, suppose that exactly two path ends lie outside $S$.
By the proof of \textup{(i)}, each attached path $P$
contains exactly one such end in $P-x$. Consequently,
the edge of $P$ incident with $x$ belongs to $F$.
Every vertex of $F$ outside $S$ and the two attached
paths has degree two in $F$.

Let $T$ be any theta graph in $H$.
We first show that $F\cap T$ is a spanning path of $T$
whose ends are diagonally opposite corners.
Each horizontal path of $T$ has $s$ internal vertices,
at least one of which belongs to $F$. Every internal
vertex belonging to $F$ has degree two in both $H$ and
$F$. It follows by induction in both directions along
the path that all its edges belong to $F$.
Both ends of the middle horizontal path have degree two
in $F$. Hence exactly one vertical edge at each end
belongs to $F$. These two edges must join the middle
path to different horizontal paths, since $F$ is acyclic.
This proves the assertion.

The two edges joining $T$ to the rest of $H$ are incident
with the two corners outside $S$. Both corners have
degree two in $F$. Thus either both edges belong to $F$
or neither does. Since consecutive theta graphs share
a connecting edge, the same alternative holds for all
theta graphs. Moreover, if $w\in V(F)$, then both edges
incident with $w$ belong to $F$.

If both connecting edges of every theta graph belong
to $F$, then every vertex of $S$ has degree two in $F$,
giving \textup{(a)}.
Otherwise, neither connecting edge of any theta graph
belongs to $F$. In particular, $w\notin V(F)$ and
$a_1,b_1$ have degree one in $F$. The remaining vertices
of $S$ are precisely the ends of the spanning paths
$F\cap T$ in the theta graphs $T$. This gives \textup{(b)}.
\end{proof}

We now apply \Lem{lem:chain} to $H_i$ and $H_j$.
The key observation is that $B_{ij}-Z_{ij}$ has exactly
$|Z_{ij}|$ components. Under the hypotheses of the following
lemma, this forces equality in \Lem{lem:chain}\textup{(i)}
for both copies of $H$. The restrictions on the path ends
then follow from \Lem{lem:chain}\textup{(ii)}.

\begin{lemma}\label{lem:forced}
\pdfbookmark[3]{Lemma \thetheorem. Ends forced in Bij}{bm-forced}%
Let $F$ be a union of disjoint paths in $B_{ij}$ with all path ends in $S_i\cup S_j\cup Z_{ij}$. If $|V(F)|>W-s$, then for some nonempty $I\subseteq\{i,j\}$ there is exactly one path end at each vertex of $\bigcup_{\nu\in I}S_\nu$ and none elsewhere. Moreover, $|V(F)|\le W-|I|$.
\end{lemma}
\begin{proof}
For each $\nu\in\{i,j\}$, fewer than $s$ vertices of $H_\nu$ lie outside $F$. By \Lem{lem:chain} at least two path ends in $F\cap H_\nu$ lie outside $S_\nu$ and each must continue to $Z_{ij}$. Also $F$ meets each $P_a$, since $|V(P_a)|=s$. No path in $F$ ends there, so both ends of each component of $F\cap P_a$ must continue to $Z_{ij}$. Thus at least $2+2+4r=2(2r+2)$
edges of $F$ enter $Z_{ij}$ from outside it. Since every vertex has degree at most two in $F$, equality holds throughout and no path ends in $Z_{ij}$.

For each $\nu\in\{i,j\}$ exactly two path ends in $F\cap H_\nu$ lie outside $S_\nu$, and any path end in $S_\nu$ remains a path end in $F$. Let $I$ consist of the indices $\nu$ for which a path in $F$ ends in $S_\nu$. Since $F$ is nonempty, so is $I$. By \Lem{lem:chain}, for every $\nu\in I$ there is exactly one path end at each vertex of $S_\nu$ and $w_\nu\notin V(F)$. The $|I|$ distinct vertices $w_\nu$ give the required bound.
\end{proof}

\section{Constructing \texorpdfstring{$G$}{G} from an auxiliary graph
\texorpdfstring{$J$}{J}}\label{sec:model}
Fix integers $r\ge 2$, $k\ge 1$ and $s\ge 4$.
Our aim is to construct a graph $G$ and, for each set $X$ in
\Thm{th:target}, a path and a cycle in $G$ avoiding all $V_{ij}$
with $i,j\in X$. Their lengths will be independent of the choice
of $X$.

We use an auxiliary graph $J$ to specify how the copies
$B_{ij}$ are connected in $G$. Each copy $B_{ij}$
corresponds to a vertex $ij$ of $J$, and each edge between
two such vertices specifies a single edge between the
corresponding copies. For each index $i$, a closed walk in a subgraph $A_i$
of $J$ specifies the sequence of copies $B_{ij}$ traversed
by the cycle associated with $i$.

We shall see that the paths and cycles can be constructed
without fixing all the edges of $J$. In \Sec{sec:optimal} we
give two additional conditions on $J$ under which these paths
and cycles are longest and $G$ is $r$-connected. We prove the
existence of such a graph $J$ in \Sec{sec:aux}.

\subsection{The auxiliary graph \texorpdfstring{$J$}{J}}\label{sec:indices}
We construct $J$ in two steps. We first specify the
graphs $A_i$ and take their union. We then add vertices
and edges to describe how the additional graphs used
to extend paths are attached to the copies $B_{ij}$.

\begin{construction}[The graph $J$]\label{con:aux}
\pdfbookmark[3]{Construction \thetheorem. The graph J}{bm-aux-con}%
Let $r\ge2$, $k\ge1$ and $m\ge2k+2$ be integers and put $U=\binom{[m]}2$. The auxiliary graph $J$ is obtained as follows. For each $i\in[m]$ choose a connected $32r$-regular graph $A_i$ on the vertex set
\[
        V(A_i)=\{ij:j\in[m]\setminus\{i\}\}.
\]
We define $J[U]$ to be the union of the graphs
$A_1,\ldots,A_m$, that is,
\[
    V(J[U])=U,\qquad
    E(J[U])=\bigcup_{i=1}^m E(A_i).
\] 
We complete the construction of $J$ by adding the
following vertices and edges.
\begin{constructionitems}
\item Choose a set $M\subseteq U$ of $k+1$ pairwise disjoint pairs. For each $ij\in M$ add two vertices, called the \termname{terminals} at $ij$, and join both of them to $ij\in V(J)$.
\item Give each terminal at $ij$ another $r-1$ neighbours in $U\setminus M$, each containing $i$ or $j$. No two terminals may share an additional neighbour.
\end{constructionitems}
\end{construction}

We choose the number $m$ of indices in \Sec{sec:replace}.
This determines the vertex sets of the $A_i$. We leave the
choice of their edges, the set $M$ and the additional neighbours
of the terminals to \Sec{sec:aux}.

For distinct $i,j\in[m]$, the graphs $A_i$ and $A_j$
have exactly one common vertex, namely $ij$. Thus the
graphs $A_i$ are pairwise edge-disjoint and $J[U]$ is
$64r$-regular.

A trail is a walk with no repeated edge.
An \termname{Euler circuit} of a graph is a closed trail
containing every edge of the graph.
Since each $A_i$ is connected and $32r$-regular,
it has an Euler circuit.

At each vertex $ij$ of $A_i$, an Euler circuit partitions the
$32r$ incident edges into $16r$ pairs. In \Cons{con:final} these
edges will correspond bijectively to the vertices of $S_i$ in
$B_{ij}$, and each pair will specify the ends of a path in $B_{ij}$.

\begin{definition}\label{def:edgepairs}
\pdfbookmark[3]{Definition \thetheorem. Pairs of consecutive edges}{bm-def-edgepairs}%
For each $i\in[m]$, fix an Euler circuit of $A_i$ and a direction
of traversal. At each vertex $ij$ of $A_i$, let $e_1,\ldots,e_{16r}$
be the edges along which the circuit enters $ij$, listed in any order.
For $1\le\ell\le16r$, let $f_\ell$ be the edge immediately following
$e_\ell$ on the circuit, read cyclically.
\end{definition}

At $ij$ we thus have two lists of ordered pairs $(e_\ell,f_\ell)$,
one from each of $A_i$ and $A_j$. To combine the two circuits,
it suffices to change the first pair in each list.

\begin{lemma}\label{lem:join}
\pdfbookmark[3]{Lemma \thetheorem. Combining Euler circuits}{bm-join}%
Let $J$ be as in \Cons{con:aux}, with the circuits of \Def{def:edgepairs}.
For each $X\subsetneq[m]$, the circuits of the $A_i$ with $i\notin X$
can be combined into an Euler circuit of $\bigcup_{i\notin X} A_i$
using only the following operation at vertices $ij$ with $i,j\notin X$.
If $(e,f)$ and $(g,h)$ are the first pairs at $ij$ for $A_i$ and
$A_j$, respectively, replace them by $(e,h)$ and $(g,f)$, leaving
all other pairs unchanged.
\end{lemma}
\begin{proof}
Fix $i\notin X$ and start with the circuit of $A_i$.
For each other $j\notin X$, let $(e,f)$ and $(g,h)$ be the first
pairs at $ij$ in the lists for $A_i$ and $A_j$, respectively.
Between $e$ and $f$ insert the entire circuit of $A_j$, starting
with $h$ and ending with $g$. This gives the required pairs
$(e,h)$ and $(g,f)$ at $ij$. The insertions take place at distinct
vertices of $A_i$. Since the circuits are edge-disjoint, the
resulting closed trail traverses every edge of the union exactly once.
\end{proof}

\subsection{Replacing the vertices of \texorpdfstring{$J$}{J}}\label{sec:replace}

We construct $G$ by replacing each vertex $ij\in U$ of $J$ by
$B_{ij}$ and each terminal $t$ by a graph $T_t$. To obtain a path
from the cycle $C_X$ of \Sec{sec:idea}, we shall delete an edge
of $C_X$ in a suitable $B_{ij}$ with $ij\in M$. If $t,t'$ are the terminals
at $ij$, we shall extend the resulting path through $T_t$ at one
end and $T_{t'}$ at the other.

\begin{construction}[The graph $T_t$]\label{con:terminal}
\pdfbookmark[3]{Construction \thetheorem. The graph Tt}{bm-con-terminal}%
Let $J$ be as in \Cons{con:aux}. Fix an integer $s\ge4$ and let
$W$ be the order of $B_{ij}$ in \Cons{con:copy}. For each terminal
$t$ of $J$, take $2r+3$ disjoint paths $R_1,\ldots,R_{2r+3}$ on
$100rkW$ vertices each. Define
\begin{equation}\label{eq:terminal}
      T_t=K_{2r+2}\vee(R_1\sqcup\cdots\sqcup R_{2r+3}),
      \qquad T=|V(T_t)|=O_r(kW).
\end{equation}
Write $Z_t$ for the vertex set of the clique $K_{2r+2}$ in $T_t$.
\end{construction}

We now choose $m$ so that the length of $C_X$ is greatest when
$|X|=2k$. By \Tab{tab:count}, $C_X$ contains
$W-|\{i,j\}\setminus X|$ vertices of $B_{ij}$ if at least one of
$i,j$ lies outside $X$, and none otherwise.

\begin{observation}\label{obs:sum}
\pdfbookmark[3]{Observation \thetheorem. The vertex count}{bm-sum}%
\proofdestination{def-length}Let $k$ and $W$ be positive integers with $W$ even.
Set $m=1+(2k-\tfrac12)W$ and $U=\binom{[m]}2$. Let $L$ denote
the value of the sum below when $|X|=2k$. For every
$X\subseteq[m]$ of size $x$,
\begin{equation}\label{eq:sum}
  \sum_{ij\in U\setminus\binom X2}\!\bigl(W-|\{i,j\}\setminus X|\bigr)
        =W\left(\binom m2-\binom x2\right)-(m-x)(m-1)
             =L-\frac W2(x-2k)^2.
\end{equation}
\end{observation}
\begin{proof}
There are $\binom m2-\binom x2$ summands. Each of the $m-x$
indices outside $X$ occurs in exactly $m-1$ of the pairs in the
sum. This gives the first equality. The second follows by
substituting $m-1=(2k-\tfrac12)W$ and completing the square in $x$.
\end{proof}

By \Lem{lem:orders}, $W$ is even and at least four, so $m$ is an
integer with $m\ge2k+2$.

\begin{construction}[The graph $G$]\label{con:final}
\pdfbookmark[3]{Construction \thetheorem. The graph G}{bm-final}%
Fix integers $r\ge2$, $k\ge1$ and $s\ge4$. With $W$ as in
\Cons{con:copy}, set $m=1+(2k-\tfrac12)W$. Take any $J$ as in
\Cons{con:aux} and fix the circuits and numberings of \Def{def:edgepairs}.

Start with the disjoint union of the graphs $B_{ij}$ for $ij\in U$
and the graphs $T_t$ of \Cons{con:terminal} for all terminals $t$.
For each edge $e$ of $J$, add exactly one edge between the two
graphs replacing the ends of $e$ and denote this edge by $e^*$.
Choose these edges to form a matching subject to the following
conditions.
\begin{constructionitems}
\item \finddef{placements}{Ends of the edges corresponding to J}For each
$ij\in U$ and $\nu\in\{i,j\}$, take the pairs $(e_\ell,f_\ell)$ at
$ij$ in the circuit of $A_\nu$ as in \Def{def:edgepairs}. In $B_{ij}$,
give $e_\ell^*$ and $f_\ell^*$ the ends $\hyperlink{def-points}{a_\ell}$
and $\hyperlink{def-points}{b_\ell}$ in $H_\nu$, respectively.

\item \proofdestination{def-xy}For $ij\in M$ with terminals $t,t'$,
choose adjacent internal vertices $x_{ij},y_{ij}$ of $P_1$ in $B_{ij}$.
The edge from $ij$ to $t$ gives an edge from $x_{ij}$ to an end
of $R_1$ in $T_t$. The edge from $ij$ to $t'$ gives an edge from
$y_{ij}$ to an end of $R_1$ in $T_{t'}$.

\item If $e$ joins a terminal $t$ to $pq\in U\setminus M$,
choose one end of $e^*$ in $Z_t$ and the other in $Z_{pq}$.
\end{constructionitems}
This defines $G$. For the partition in \Thm{th:target}, set
\[
 V_{ij}=
 \begin{cases}
 V(B_{ij}) &\text{if $ij\notin M$,}\\
 V(B_{ij})\cup V(T_t)\cup V(T_{t'}) &\text{if $ij\in M$ with terminals $t,t'$.}
 \end{cases}
\]
\end{construction}

We next verify that the edges $e^*$ can be chosen as required
and reduce the connectivity assertion of \Thm{th:target} to
proving that $J$ is $r$-edge-connected.

\begin{lemma}\label{lem:assembly}
\pdfbookmark[3]{Lemma \thetheorem. From edge connectivity of J to vertex connectivity of G}{bm-assembly}%
The edges $e^*$ in \Cons{con:final} can be chosen to form a matching.
The sets $V_{ij}$ partition $V(G)$ and each induces a connected
subgraph. If $J$ is $r$-edge-connected, then $G$ is $r$-connected.
\end{lemma}
\begin{proof}
At $ij$, the edges of $A_i$ and $A_j$ incident with $ij$ correspond
bijectively to the vertices of $S_i\cup S_j$ in $B_{ij}$. For
$ij\in M$, the two edges to $T_t$ and $T_{t'}$ have distinct ends
on $P_1$ and their other ends lie outside $Z_t$ and $Z_{t'}$.
The remaining edges require $r-1$ distinct vertices of each $Z_t$
and at most one vertex of each $Z_{pq}$, since no two terminals
share an additional neighbour. This gives the matching. The sets $V_{ij}$ partition
$V(G)$ by construction. Each induces a connected subgraph, since
for $ij\in M$ an edge joins each of $T_t,T_{t'}$ to $B_{ij}$.

Delete fewer than $r$ vertices of $G$. Each $B_{ij}$ remains
connected by \Lem{lem:orders}, and each $T_t$ remains connected
because at least one vertex of $Z_t$ remains. Since the edges
$e^*$ form a matching, each deleted vertex removes at most one
of them. Contracting these connected subgraphs and discarding
loops gives $J$ with fewer than $r$ edges deleted. Thus $G$ is
$r$-connected if $J$ is $r$-edge-connected.
\end{proof}

For $|X|=2k$, we seek a longest path in $G$ meeting precisely
the same sets $V_{ij}$ as $C_X$. We construct the path from
$C_X$ in \Sec{sec:optimum} using part~\textup{(i)} of the following
lemma. In \Sec{sec:optimal} we use part~\textup{(ii)} to show
that a longer path would yield a cycle longer than $C_X$.

\begin{lemma}\label{lem:open}
\pdfbookmark[3]{Lemma \thetheorem. Extending a path and recovering a cycle}{bm-open}%
Let $G$ be as in \Cons{con:final} and let $t,t'$ be the terminals
at $ij\in M$.
\begin{enumerate}\setlength{\itemsep}{2pt}
\item[\textup{(i)}] If a cycle $C$ contains the edge
$\hyperlink{def-xy}{x_{ij}y_{ij}}$ and is disjoint from
$T_t\cup T_{t'}$, then $C-x_{ij}y_{ij}$ extends to a path
with vertex set $V(C)\cup V(T_t)\cup V(T_{t'})$.
\item[\textup{(ii)}] If a path $Q$ contains more than $2T-100rkW$
vertices of $T_t\cup T_{t'}$, then deleting these vertices from $Q$
leaves an $(x_{ij},y_{ij})$-path.
\end{enumerate}
\end{lemma}
\begin{proof}
\textup{(i)}
In $T_t$, concatenate $R_1,\ldots,R_{2r+3}$ using a distinct
vertex of $Z_t$ between each pair of consecutive paths. This gives a
spanning path starting at the neighbour of $x_{ij}$ in $T_t$.
Similarly, $T_{t'}$ has a spanning path starting at the neighbour
of $y_{ij}$ in $T_{t'}$. These two paths extend $C-x_{ij}y_{ij}$
at its two ends.

\smallskip
\noindent
\textup{(ii)}
Each $R_a$ has $100rkW$ vertices, so $Q$ meets every $R_a$ in
both $T_t$ and $T_{t'}$. Hence $Q\cap(T_t-Z_t)$ has at least
$2r+3$ components, each a path. These paths have at least $2(2r+3)$
ends in total, counting a one-vertex path twice.

At most $2|Z_t|=2(2r+2)$ of these ends can be incident with
edges of $Q$ to $Z_t$. The edge from $R_1$ to $x_{ij}$ is the
only edge of $G$ from $T_t-Z_t$ to a vertex outside $T_t$.
Thus at least one end of $Q$ lies in $T_t-Z_t$. The same argument
gives an end in $T_{t'}-Z_{t'}$.

Since $Q$ has exactly two ends, equality holds in both counts.
In particular, $Q$ contains the edge from $R_1$ to $x_{ij}$ and
exactly $2|Z_t|$ edges between $T_t-Z_t$ and $Z_t$. Every vertex
of $Z_t$ thus has both its neighbours on $Q$ in $T_t-Z_t$.
Hence $Q$ has exactly one edge leaving $T_t$, and it is incident
with $x_{ij}$. The analogous edge for $T_{t'}$ is incident with
$y_{ij}$. Deleting the vertices in the two graphs leaves the
subpath of $Q$ between $x_{ij}$ and $y_{ij}$.
\end{proof}

\subsection{Long paths and cycles avoiding prescribed sets}\label{sec:optimum}

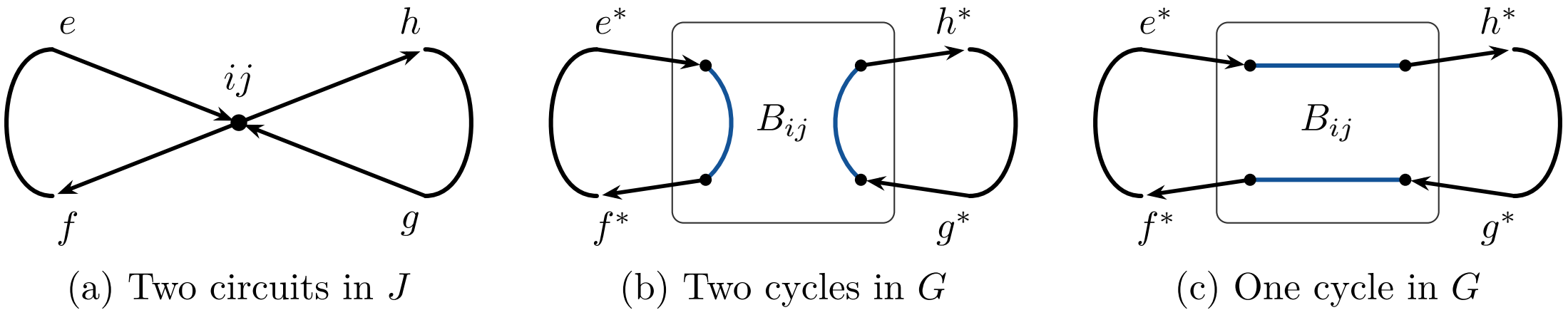
\begin{figure}[!htb]
\centering
\begin{tikzpicture}[x=1cm,y=1cm,font=\small,line cap=round,line join=round,
     edgearrow/.style={-{Stealth[length=1.8mm]},line width=1.05pt,shorten >=1.4pt},
     stroke/.style={line width=1.15pt}]
\foreach \panel/\offset in {0/0,1/5.05,2/10.10}{
 \begin{scope}[shift={(\offset,0)}]
 \ifnum\panel=0
   \coordinate (a) at (0,0);\coordinate (b) at (0,0);
   \coordinate (c) at (0,0);\coordinate (d) at (0,0);
   \node[above=3pt] at (0,0) {$ij$};
   \def\edgeMark{}
 \else
   \draw[ink!80,rounded corners=3pt] (-1.03,-.93) rectangle (1.03,.93);
   \node at (0,0) {$B_{ij}$};
   \coordinate (a) at (-.72,.53);\coordinate (b) at (-.72,-.53);
   \coordinate (c) at (.72,-.53);\coordinate (d) at (.72,.53);
   \def\edgeMark{^{*}}
 \fi
 \draw[stroke,ink] (-1.73,.68) to[out=180,in=180,looseness=1.07] (-1.73,-.68);
 \draw[stroke,ink] (1.73,.68) to[out=0,in=0,looseness=1.07] (1.73,-.68);
\draw[edgearrow,ink] (-1.73,.68) node[above,xshift=4pt] {$e\edgeMark$} --(a);
 \draw[edgearrow,ink] (b)--(-1.73,-.68) node[below,xshift=4pt] {$f\edgeMark$};
 \draw[edgearrow,ink] (1.73,-.68) node[below,xshift=-4pt] {$g\edgeMark$} --(c);
 \draw[edgearrow,ink] (d)--(1.73,.68) node[above,xshift=-4pt] {$h\edgeMark$};
 \ifcase\panel
  \fill[ink] (0,0) circle(2.2pt);
  \node at (0,-1.55) {(a) Two circuits in $J$};
 \or
  \draw[stroke,accent] (a) to[bend left=50] (b);
  \draw[stroke,accent] (c) to[bend left=50] (d);
  \node at (0,-1.55) {(b) Two cycles in $G$};
 \or
  \draw[stroke,accent] (a)--(d) (c)--(b);
  \node at (0,-1.55) {(c) One cycle in $G$};
 \fi
 \ifnum\panel>0
  \foreach \v in {a,b,c,d}\fill[ink] (\v) circle(1.6pt);
 \fi
 \end{scope}}
  \figureanchor{fig:exchange}
\end{tikzpicture}
\caption{\small The first pairs at $ij$ in (a) are $(e,f)$ for
$A_i$ and $(g,h)$ for $A_j$. The outer arcs include all other
occurrences of $ij$. Replacing these pairs by $(e,h)$ and $(g,f)$
changes the two blue paths in $B_{ij}$ and combines the two
cycles in (b) into the cycle in (c).}\label{fig:exchange}
\end{figure}

For each $X\subseteq[m]$ of size $2k$, we shall construct a
cycle and a path in $G$ disjoint from every $V_{ij}$ with $i,j\in X$.
The main step is to realise the Euler circuit of \Lem{lem:join}
as a cycle in $G$. As \Fig{fig:exchange} illustrates, combining
two circuits at $ij$ changes only the pairing of the four
corresponding ends in $B_{ij}$.

\begin{lemma}\label{lem:count}
\pdfbookmark[3]{Lemma \thetheorem. Cycles and paths avoiding prescribed sets}{bm-count}%
Let $G$ be as in \Cons{con:final}, with $L$ and $T$ as
in~\eqref{eq:sum} and~\eqref{eq:terminal}, respectively.
For every $X\subseteq[m]$ of size $2k$, there are a cycle of length
$L$ and a path on $L+2T$ vertices in $G$, each disjoint from every
$V_{ij}$ with $i,j\in X$.
\end{lemma}
\begin{proof}
Let $X\subsetneq[m]$ and take the Euler circuit of
$\bigcup_{i\notin X} A_i$ given by \Lem{lem:join}. Its vertex
set is $U\setminus\binom X2$, since $ij$ belongs to $A_i$ and
$A_j$ and to no other $A_\nu$. Whenever $e$ and $f$ are consecutive
edges of the circuit at $ij$, we need a path in $B_{ij}$ joining
the ends of $e^*$ and $f^*$ in this copy.

Fix such a vertex $ij$ and put $I=\{i,j\}\setminus X$.
For $\nu\in I$, the edges $e_\ell^*,f_\ell^*$ for the $\ell$th
pair in $A_\nu$ have ends $a_\ell,b_\ell$ in $H_\nu$ by
\Cons{con:final}. Each unchanged pair thus requires an
$(a_\ell,b_\ell)$-path. If the first pairs at $ij$ were changed,
then $I=\{i,j\}$ and each $a_1$ must be joined to the $b_1$
in the other copy of $H$. In either case, \Lem{lem:local}
gives disjoint paths with the required ends covering exactly
$W-|I|$ vertices of $B_{ij}$.

Replace each edge $e$ of the Euler circuit by $e^*$ and connect
successive edges by the paths just constructed.
Since the paths are disjoint and the circuit traverses each edge
exactly once, the result is a cycle $C_X$ in $G$. The cycle
meets precisely the copies $B_{ij}$ with
$ij\notin\binom X2$ and is disjoint from every $T_t$.
By~\eqref{eq:sum}, it has length $L$ when $|X|=2k$.

\begin{figure}[!htb]
\centering
\begin{tikzpicture}[x=1cm,y=1cm,font=\small,line cap=round,line join=round]
  \foreach \yy in {1.82,0}{
    \begin{scope}[shift={(0,\yy)}]
      \draw[ink,line width=1.15pt] (4.68,0)--(7.20,0) (7.96,0)--(10.48,0);
      \foreach \xx in {5.32,5.96,6.60,8.56,9.20,9.84}
          \fill[ink] (\xx,0) circle(1.5pt);
      \foreach \xx in {7.40,7.58,7.76} \fill[ink] (\xx,0) circle(.63pt);
    \end{scope}
  }
  \draw[ink,densely dashed,line width=1pt] (4.68,1.82)
         .. controls (5.45,3.13) and (9.71,3.13) .. (10.48,1.82);
  \node at (7.58,2.27) {$C_X$};
  \node[left=3pt] at (4.68,1.82) {$x_{ij}$};
  \node[right=3pt] at (10.48,1.82) {$y_{ij}$};
  \node[below=3pt] at (7.58,1.82) {$C_X-x_{ij}y_{ij}$};
  \foreach \pos/\flip/\term in {0/1/t,15.16/-1/{t'}}{
    \begin{scope}[shift={(\pos,0)},xscale=\flip]
      \draw[ink!80,rounded corners=3pt] (.12,-.39) rectangle (3.07,.39);
      \node[above] at (1.595,.40) {$T_{\term}$};
      \draw[accent,line width=1.35pt] (.40,0)--(1.23,0) (1.96,0)--(2.79,0);
      \foreach \xx in {.83,2.36} \fill[accent] (\xx,0) circle(1.5pt);
      \foreach \xx in {1.415,1.595,1.775} \fill[accent] (\xx,0) circle(.63pt);
      \draw[accent,line width=1.35pt] (2.79,0)--(4.68,0);
      \foreach \xx in {.40,2.79} \fill[ink] (\xx,0) circle(2pt);
    \end{scope}
  }
  \node[above=3pt] at (4.68,0) {$x_{ij}$};
  \node[above=3pt] at (10.48,0) {$y_{ij}$};
  \foreach \xx in {4.68,10.48} \foreach \yy in {0,1.82}
    \fill[ink] (\xx,\yy) circle(2.15pt);
  \foreach \start/\finish/\count in {.12/3.07/T,4.68/10.48/L,12.09/15.04/T}
    \draw[ink,decorate,decoration={brace,mirror,amplitude=4.2pt}]
         (\start,-.53)--(\finish,-.53) node[midway,below=5pt] {$\count$ vertices};
  \figureanchor{fig:terminal}
\end{tikzpicture}
\caption{\small Replacing the dashed edge $x_{ij}y_{ij}$ of
$C_X$ by the two blue paths gives a path on $L+2T$ vertices.
Deleting the added vertices and restoring the edge recovers
$C_X$.}\label{fig:terminal}
\end{figure}
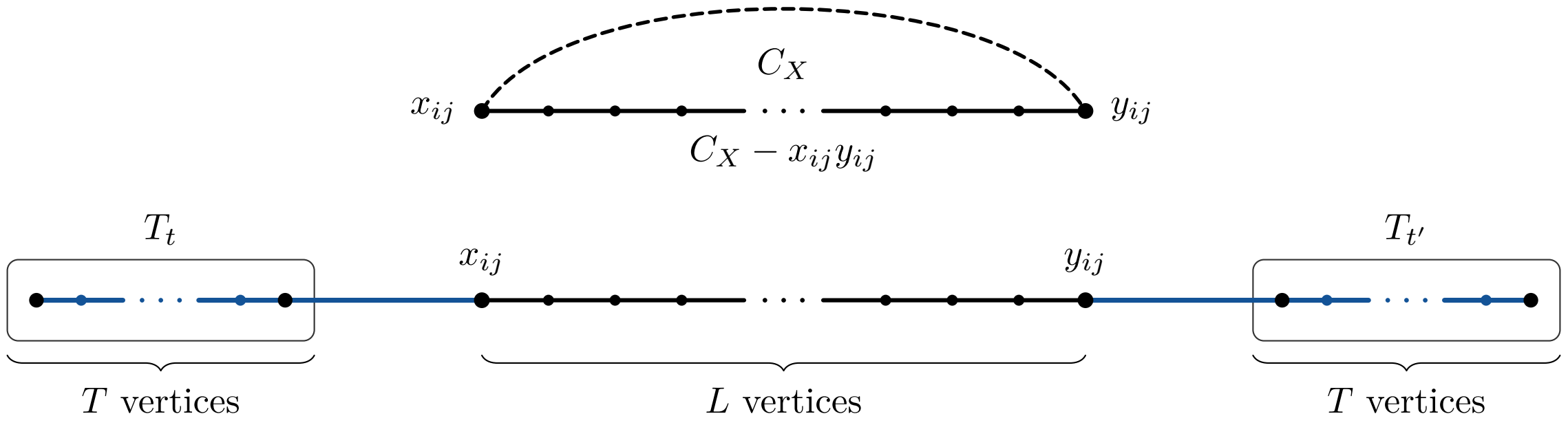

Suppose now that $|X|=2k$. The pairs in $M$ contain $2k+2$
distinct indices, so some $ij\in M$ has an index outside $X$.
The paths given by \Lem{lem:local} in this $B_{ij}$ contain $P_1$,
so $x_{ij}y_{ij}$ is an edge of $C_X$. Let $t,t'$ be the terminals
at $ij$. By \Lem{lem:open}\textup{(i)}, we may delete this edge
and extend the resulting path through $T_t$ and $T_{t'}$
(see \Fig{fig:terminal}). All $2T$ new vertices lie in $V_{ij}$,
so the path remains disjoint from every $V_{pq}$ with $p,q\in X$.
\end{proof}

\section{Longest paths and cycles in \texorpdfstring{$G$}{G}}\label{sec:optimal}

In \Sec{sec:model} we fixed $r,k,s$, which determine the number
$m$ of indices and hence the vertex set of each $A_i$. We left
the choice of the edges of the $A_i$, the set $M$ and the
additional neighbours of the terminals open, subject only to
the requirements of \Cons{con:aux}.

For every such choice and every $X\subseteq[m]$ of size $2k$,
\Lem{lem:count} gives a cycle of length $L$ and a path on
$L+2T$ vertices in $G$, both disjoint from every $V_{ij}$
with $i,j\in X$.

Our aim is to ensure that these paths and cycles are longest
in $G$ and that $G$ is $r$-connected. The following lemma
gives two conditions on $J$ that together suffice. One concerns
edge cuts in each $A_i$ and the other concerns walks in $J$.
\finddef[2]{walk}{Non-backtracking walks}A walk $v_0\ldots v_\ell$
is \termname{non-backtracking} if $v_{j-1}\ne v_{j+1}$ whenever
$1\le j<\ell$.

\begin{lemma}\label{lem:outside}
\pdfbookmark[2]{Lemma \thetheorem. Sufficient conditions for connectivity and optimality}{bm-outside}%
Fix $r\ge2$. Let $D$ be a sufficiently large integer in terms of $r$,
and let $k,s$ be sufficiently large in terms of $r,D$.
Let $G$ be obtained from $J$ by \Cons{con:final}.
Suppose that $J$ satisfies the following conditions.
\begin{enumerate}\setlength{\itemsep}{2pt}
\item[\hyperlink{use-agreement}{\normalfont(i)}]
For every $i\in[m]$ and every $Y\subseteq V(A_i)$ with
$|Y|\le (m-1)/2$, at least $r|Y|$ edges of $A_i$ join $Y$ to
$V(A_i)\setminus Y$.
\item[\hyperlink{use-walk}{\normalfont(ii)}]
For every non-backtracking walk of length $Dk$ in $J$, the
vertices $ij\in U$ on the walk together contain at least
$(D-5r)k$ distinct indices. All terminals on the walk, if any,
are at a single pair $ij\in M$, and no terminal occurs twice.
\end{enumerate}
Then $G$ is $r$-connected, every cycle in $G$ has length at most
$L$ and every path in $G$ has at most $L+2T$ vertices, where $L$
and $T$ are given by~\eqref{eq:sum} and~\eqref{eq:terminal}.
\end{lemma}

We prove in \Sec{sec:aux} that such a graph $J$ exists.
For the rest of this section we assume the hypotheses of
\Lem{lem:outside}.

Given a path or cycle $Q$ in $G$, we choose a set
$X\subseteq[m]$ in \Sec{sec:loss} so as to compare $Q$ with
the union $\bigcup_{i\notin X} A_i$. In \Sec{sec:gain} we use
condition~\textup{(ii)} to bound the number of copies $B_{ij}$
with $i,j\in X$ met by $Q$. We complete the
\hyperlink{proof-outside}{proof of Lemma~\ref*{lem:outside}}
in \Sec{sec:comparison}.

\subsection{Consequences of the cut condition}\label{sec:conditions}

Condition~\textup{(i)} of \Lem{lem:outside} makes each $A_i$
an edge expander. The following lemma establishes the
$r$-connectivity of $G$. Its second assertion will allow us
in \Sec{sec:loss} to decide whether $i$ belongs to $X$ by
examining a single component of $A_i$ after deleting certain
vertices.

\begin{lemma}\label{lem:robust}
\pdfbookmark[3]{Lemma \thetheorem. Connectivity and deletions in Ai}{bm-robust}%
Let $G$ be obtained from $J$ by \Cons{con:final}. If $J$ satisfies
\Lem{lem:outside}\textup{(i)}, then $G$ is $r$-connected.
Moreover, for every $i\in[m]$ and $Y\subsetneq V(A_i)$, at most
$32|Y|$ vertices of $A_i-Y$ lie outside a largest component.
\end{lemma}
\begin{proof}
\proofdestination{use-agreement}Apply \textup{(i)} to the smaller
side of any cut of $A_i$ with both sides nonempty. The cut has at
least $r$ edges. Deleting fewer than $r$ edges of $J$ therefore
leaves every $A_i$ connected. Any two of the $A_i$ still share
a vertex, and every terminal retains a neighbour in $U$. Thus
$J$ is $r$-edge-connected and \Lem{lem:assembly} gives the first
assertion.

Fix a largest component of $A_i-Y$. Every other component has
at most $(m-1)/2$ vertices. If it has $v$ vertices, then at
least $rv$ edges of $A_i$ join it to $Y$ by \textup{(i)}.
Since the sum of the degrees in $A_i$ of the vertices of $Y$
is $32r|Y|$, these other components have at most $32|Y|$ vertices
in total.
\end{proof}

\subsection{Choosing the graphs \texorpdfstring{$A_i$}{Ai} for comparison}\label{sec:loss}

For a given $X\subsetneq[m]$, the cycle $C_X$ in \Sec{sec:optimum}
contains exactly those edges $e^*$ for which $e$ belongs to
$\bigcup_{i\notin X} A_i$. We now start with an arbitrary path
or cycle $Q$ in $G$ and choose $X$ by examining which edges $e^*$
belong to $Q$. Here $X$ may have any size.

\begin{definition}\label{def:used}
\pdfbookmark[3]{Definition \thetheorem. The subgraph FX of J}{bm-def-used}%
For a path or cycle $Q$ in $G$, put
$E_J(Q)=\{e\in E(J):e^*\in E(Q)\}$. For $X\subseteq[m]$, let
$F_X$ be the subgraph of $J$ with edge set
\begin{equation}\label{eq:difference}
    E(F_X)=E_J(Q)\ \triangle\ \bigcup_{i\notin X}E(A_i)
\end{equation}
and vertex set consisting of the ends of these edges.
Here $\triangle$ denotes symmetric difference.
\end{definition}

Thus $F_X$ has no edges when $Q=C_X$, while $E(F_X)=E_J(Q)$
when $X=[m]$. For each $B_{ij}$ met by $Q$, we compare the
number of vertices of $Q$ in $B_{ij}$ with
$W-|\{i,j\}\setminus X|$. This is the contribution of $B_{ij}$
to~\eqref{eq:sum} if $i$ or $j$ lies outside $X$. For each
additional copy, with $i,j\in X$, we count all $W$ vertices.

The next lemma gives a lower bound on the loss relative to
this count in terms of $|E(F_X)|$. In \Sec{sec:gain} the same
quantity bounds the number of additional copies from above.

\begin{lemma}\label{lem:loss}
\pdfbookmark[3]{Lemma \thetheorem. Vertices of Q in the copies Bij}{bm-loss}%
Under the hypotheses of \Lem{lem:outside}, let $Q$ be a path
or cycle in $G$ with $E_J(Q)\ne\varnothing$. Set $\delta=1$
for a path and $\delta=0$ for a cycle. Let $z$ count the pairs
$ij\in M$ for which $Q$ meets $T_t\cup T_{t'}$, where $t,t'$
are the terminals at $ij$. For some $X\subseteq[m]$, the total
number of vertices of $Q$ in the copies $B_{ij}$ is at most
\[
  \sum_{\substack{ij\in U\\ Q\text{ meets }B_{ij}}}
       \!\!\bigl(W-|\{i,j\}\setminus X|\bigr)
       -cW|E(F_X)|+W(z+2\delta),
\]
where $F_X$ is given by \Def{def:used} and $c>0$ depends only on $r$.
\end{lemma}
\begin{proof}
Let $Y$ be the set of vertices $ij\in U$ satisfying at least
one of the following conditions.
\begin{itemize}\setlength{\itemsep}{1pt}
\item An end of $Q$ lies in $B_{ij}$.
\item We have $ij\in M$ and $Q$ contains an edge from $B_{ij}$ to
$T_t$ for one of the terminals $t$ at $ij$.
\item The copy $B_{ij}$ contains at least one and at most $W-s$
vertices of $Q$.
\end{itemize}
For $ij\notin Y$, \Lem{lem:forced} restricts the edges incident
with $ij$ that can belong to $E_J(Q)$.

\begin{claim}
For each $ij\in U\setminus Y$ there is an $I\subseteq\{i,j\}$
such that the edges in $E_J(Q)$ incident with $ij$ are precisely
the edges of $\bigcup_{\nu\in I}A_\nu$ incident with $ij$.
If $Q$ meets $B_{ij}$, it covers at most $W-|I|$ vertices there.
\end{claim}

If $Q$ is disjoint from $B_{ij}$, take $I=\varnothing$. Otherwise
$Q$ meets both $B_{ij}$ and the rest of $G$, since it contains
an edge $e^*$. Hence $Q\cap B_{ij}$ consists of disjoint paths
covering more than $W-s$ vertices. Each end of these paths is
incident with an edge of $Q$ leaving $B_{ij}$, since no end of
$Q$ lies in $B_{ij}$. If $ij\in M$, the second condition defining $Y$ excludes
both edges from $B_{ij}$ to the graphs at its terminals.
Hence all the path ends lie in $S_i\cup S_j\cup Z_{ij}$.

By \Lem{lem:forced}, for some nonempty $I\subseteq\{i,j\}$ the
paths cover at most $W-|I|$ vertices and have exactly one end at
each vertex of $\bigcup_{\nu\in I}S_\nu$ and none elsewhere.
By \Cons{con:final}, the \hyperlink{def-placements}{edges $e^*$}
with an end in $S_\nu$ correspond precisely to the edges of
$A_\nu$ incident with $ij$. This proves the claim.

For each $i\in[m]$, delete the vertices of $Y\cap V(A_i)$
from $A_i$. At each remaining vertex, either all or none of
the edges incident with it in $A_i$ belong to $E_J(Q)$.
At adjacent vertices the common edge determines which
alternative holds at both ends. Hence the same alternative
holds throughout each component.

If no vertex of $A_i$ remains, include $i$ in $X$. Otherwise
choose a largest component of the remaining graph. By
\Lem{lem:robust}, this component contains all but at most
$32|Y\cap V(A_i)|$ remaining vertices. We include $i$ in $X$
if and only if no edge of $A_i$ incident with a vertex of
this component belongs to $E_J(Q)$.

Enlarge $Y$ to $Y'$ by adding, for each $i$, the remaining
vertices outside the chosen component. Since each $ij\in Y$
belongs to exactly two graphs, $A_i$ and $A_j$, summing over
$i$ gives
\[
  |Y'|\le |Y|+32\sum_{i=1}^m|Y\cap V(A_i)|=65|Y|.
\]
At each $ij\in U\setminus Y'$ the claim holds with
$I=\{i,j\}\setminus X$. By~\eqref{eq:difference}, no edge of
$F_X$ is incident with such a vertex. Every edge of $J$ has
an end in $U$, where all degrees are at most $64r+2$. Hence
\[
  |E(F_X)|\le(64r+2)|Y'|\le65(64r+2)|Y|.
\]

For each copy $B_{ij}$ met by $Q$, consider the difference
\[
   |V(Q)\cap V(B_{ij})|-\bigl(W-|\{i,j\}\setminus X|\bigr).
\]
It is nonpositive outside $Y'$ and at most two on $Y'$. At most
$2\delta$ pairs satisfy the first condition defining $Y$, and at
most $z$ satisfy the second. For each of the remaining pairs in $Y$
the third condition holds, so the difference is at most $2-s$.
The sum of the differences is therefore at most
\[
   130|Y|-s(|Y|-z-2\delta)
   \le -\tfrac12 s|Y|+W(z+2\delta)
   \le -cW|E(F_X)|+W(z+2\delta).
\]
Here $s$ is sufficiently large and $s\le W=O_r(s)$ by
\Lem{lem:orders}, so $c>0$ depends only on $r$.
\end{proof}

\subsection{Counting vertices of \texorpdfstring{$F_X$}{FX}}\label{sec:gain}

Let $Q$ and $X$ be as in \Lem{lem:loss}. If $Q$ meets $B_{ij}$
with $i,j\in X$, then $ij\in V(F_X)$. Indeed, $Q$ contains an
edge $e^*$ leaving this copy, and $e$ belongs to none of the
graphs $A_\nu$ with $\nu\notin X$. Likewise, if $Q$ meets $T_t$,
then $t\in V(F_X)$.

\begin{observation}\label{obs:parity}
\pdfbookmark[3]{Observation \thetheorem. Parity in the symmetric difference}{bm-parity}%
For any $X\subseteq[m]$, every vertex of $F_X$ in \Def{def:used}
has even degree if $Q$ is a cycle. If $Q$ is a path, at most two
vertices of $F_X$ have odd degree.
\end{observation}
\begin{proof}
Fix a vertex $v$ of $J$. Sum the degrees in $Q$ of the vertices
of $Q$ in the graph $B_{ij}$ or $T_t$ corresponding to $v$.
Each edge of $Q$ inside this graph contributes two, and each edge
of $Q$ leaving it contributes one. Thus the number of edges of
$E_J(Q)$ incident with $v$ has the same parity as the number of
ends of $Q$ in this graph. Taking the symmetric difference
in~\eqref{eq:difference} preserves this parity, since the $A_i$
are edge-disjoint and all their degrees are even.
\end{proof}

We now bound the number of copies $B_{ij}$ with $i,j\in X$
met by $Q$ and the number of pairs in $M$ at which $Q$ meets
a graph $T_t$. Since $F_X$ has no isolated vertices by
\Def{def:used}, \Obs{obs:parity} allows us to apply the
following lemma to $F_X$ with $\delta=0$ for a cycle and
$\delta=1$ for a path.

\begin{lemma}\label{lem:walk}
\pdfbookmark[3]{Lemma \thetheorem. Counting pairs and terminals}{bm-walk}%
Let $J$ be as in \Cons{con:aux} and suppose that
\Lem{lem:outside}\textup{(ii)} holds.
Let $F$ be a subgraph of $J$ with no isolated vertices and
at most $2\delta$ vertices of odd degree, where $\delta\in\{0,1\}$.
Then at most $|E(F)|/(Dk)+\delta$ pairs in $M$ have a terminal
in $V(F)$. Moreover, for every $X\subseteq[m]$,
\[
  \left|V(F)\cap\binom X2\right|
    \le (|X|+6rk)\left(\frac{|E(F)|}{Dk}+\delta\right).
\]
\end{lemma}
\begin{proof}
\proofdestination{use-walk}For each pair in $M$ with a terminal in
$V(F)$ choose one such terminal. Consider a non-backtracking walk
$v_0\ldots v_{Dk}$ in $J$. By \Lem{lem:outside}\textup{(ii)},
the walk contains at most one chosen terminal and contains it
at most once.

Fix $X\subseteq[m]$ and let $a$ be the number of $j$ with
$v_j\in\binom X2$. Replace each terminal in the sequence by the
pair in $M$ at which it was added. Consecutive pairs now intersect
by \Cons{con:aux}. The union of these pairs with $X$ contains all
the indices on the original walk. The first pair adds at most two
indices to $X$ and each subsequent pair adds at most one. The $a$
terms already in $\binom X2$ add none. Hence
\[
   (D-5r)k\le |X|+Dk+2-a,
   \qquad\text{so}\qquad a\le |X|+6rk.
\]

In either case we have a set $R$ of vertices of $J$ and a bound
$b$ on the number of occurrences of vertices of $R$ in every
non-backtracking walk of length $Dk$. For the set of chosen
terminals we have $b=1$, and for $R=\binom X2$ we have $b=|X|+6rk$.

Each component of $F$ has an even number of vertices of odd
degree. Thus all but at most $\delta$ components have an Euler
circuit. If a component has two vertices of odd degree, its edges
can be traversed in a single trail with these two ends.
Consider first a closed trail $u_0u_1\ldots u_\ell$ with
$u_\ell=u_0$. Read the subscripts modulo $\ell$. For each
$0\le j<\ell$, the walk $u_j\ldots u_{j+Dk}$ is non-backtracking,
even if $Dk>\ell$, since consecutive edges of the closed trail
are distinct. Among the first $Dk$ terms of each walk, at most
$b$ belong to $R$. Summing over $j$ counts every term
$u_0,\ldots,u_{\ell-1}$ exactly $Dk$ times. Thus the trail
contains at most $b\ell/(Dk)$ distinct vertices of $R$.

Divide a trail of length $\ell$ with distinct ends into consecutive
subtrails of length $Dk$, with the last possibly shorter.
There are at most $\ell/(Dk)+1$ subtrails. Since $J$ has minimum
degree at least two, a shorter subtrail extends to a non-backtracking
walk of length $Dk$. Summing over the components gives
$|V(F)\cap R|\le b(|E(F)|/(Dk)+\delta)$ in both cases.
\end{proof}

\subsection{Completing the proof of \Lem{lem:outside}}\label{sec:comparison}

For cycles, the following lemma gives the bound required in
\Lem{lem:outside}. For paths, we first bound the number of
vertices outside the two graphs $T_t,T_{t'}$ at a suitable
pair in $M$. A path on at least $L+2T$ vertices must then
contain enough vertices of $T_t\cup T_{t'}$ for
\Lem{lem:open}\textup{(ii)} to apply, reducing the problem
to the bound for cycles.

\begin{lemma}\label{lem:compare}
\pdfbookmark[3]{Lemma \thetheorem. Cycles and paths outside the graphs at two terminals}{bm-compare}%
Under the hypotheses of \Lem{lem:outside}, the following hold.
\begin{enumerate}\setlength{\itemsep}{2pt}
\item[\textup{(i)}] Every cycle in $G$ has length at most $L$.
\item[\textup{(ii)}] For every path $Q$ in $G$ there is a pair
$ij\in M$ with terminals $t,t'$ such that at most $L+12rkW$
vertices of $Q$ lie outside $T_t\cup T_{t'}$.
\end{enumerate}
\end{lemma}
\begin{proof}
Let $Q$ be a cycle or a path in $G$. If $E_J(Q)=\varnothing$,
then $Q$ lies in a single $B_{ij}$ or $T_t$. Thus
$\ord Q\le\max\{W,T\}<L$ for large $k$. Indeed,
$T=O_r(kW)$ by~\eqref{eq:terminal}, whereas at $|X|=2k$ the sum
in~\eqref{eq:sum} has at least $\binom{m-2k}2$ terms of size
at least $W-2$.

Otherwise choose $X$ as in \Lem{lem:loss} and put $x=|X|$.
As in that lemma, set $\delta=0$ for a cycle and $\delta=1$ for
a path. Let $a$ count the copies $B_{ij}$ met by $Q$ with $i,j\in X$,
and let $z$ count the pairs in $M$ at which $Q$ meets at least
one of the two graphs $T_t,T_{t'}$. Each of the $a$ pairs belongs
to $V(F_X)$, and each of the $z$ pairs has a terminal in $V(F_X)$.
By \Obs{obs:parity} and \Lem{lem:walk}, we have
\[
  z\le\frac{|E(F_X)|}{Dk}+\delta,\qquad
  a\le(x+6rk)\left(\frac{|E(F_X)|}{Dk}+\delta\right).
\]

The terms in the sum in \Lem{lem:loss} with $ij\notin\binom X2$
contribute at most the sum in~\eqref{eq:sum}. Each of the other
$a$ terms is $W$. For fixed $|E(F_X)|$, the bound on $a$ is linear
in $x$. The quadratic term in~\eqref{eq:sum} gives a bound
independent of $x$. More precisely,
\begin{equation}\label{eq:gain}
 \begin{aligned}
  \sum_{\substack{ij\in U\\ Q\text{ meets }B_{ij}}}\!\!\bigl(W-|\{i,j\}\setminus X|\bigr)
       &\le L+W\left(a-\frac{(x-2k)^2}{2}\right)\\
&\le L+10rkW\left(\frac{|E(F_X)|}{Dk}+\delta\right).
 \end{aligned}
\end{equation}
For the second inequality, the case $x=0$ follows from $a=0$.
For $x>0$, the bound $a\le\binom x2\le x^2/2$ gives
\[
 a-\frac{(x-2k)^2}{2}
 \le a\left(1-\left(1-\frac{2k}{x}\right)^2\right)
 \le a\min\{1,4k/x\}.
\]
The bound on $a$ now gives~\eqref{eq:gain}, since
$(x+6rk)\min\{1,4k/x\}\le (4+6r)k\le10rk$.

Among the pairs in $M$, choose $ij$ with terminals $t,t'$ so
that $b=|V(Q)\cap V(T_t\cup T_{t'})|$ is as large as possible.
Thus at most $zb$ vertices of $Q$ lie in the union of the graphs
at all terminals.
Adding this to the estimate in \Lem{lem:loss} and using
\eqref{eq:gain} and the bound on $z$, we obtain
\begin{align*}
 \ord Q
&\le L+10rkW\left(\frac{|E(F_X)|}{Dk}+\delta\right)-cW|E(F_X)|+W(z+2\delta)+zb\\
   &\le L+(b+12rkW)\left(\frac{|E(F_X)|}{Dk}+\delta\right)-cW|E(F_X)|\\
   &\le L+\delta(b+12rkW).
\end{align*}
For the last inequality, $b\le2T=O_r(kW)$ by~\eqref{eq:terminal}.
Since $c$ depends only on $r$, we may take $D$ large enough in
terms of $r$ that $(b+12rkW)/(Dk)\le cW$.

If $Q$ is a cycle, then $\delta=0$, giving \textup{(i)}.
If $Q$ is a path, then $\delta=1$ and
$\ord Q-b\le L+12rkW$, giving \textup{(ii)}.
\end{proof}

\begin{proof}[\normalfont\textbf{Proof of \Lem{lem:outside}.}]
\lateproof{outside}{Lemma \ref*{lem:outside}}By
\Lem{lem:robust}, $G$ is $r$-connected, and by
\Lem{lem:compare}\textup{(i)} every cycle has length at most $L$.
Let $Q$ be a path on at least $L+2T$ vertices.
By \Lem{lem:compare}\textup{(ii)}, there are terminals $t,t'$ at
some $ij\in M$ such that $Q$ contains at least
\[
       \ord Q-(L+12rkW)\ \ge\ 2T-12rkW\ >\ 2T-100rkW
\]
vertices of $T_t\cup T_{t'}$. By \Lem{lem:open}\textup{(ii)},
deleting these vertices from $Q$ leaves an $(x_{ij},y_{ij})$-path
on at least $\ord Q-2T\ge L$ vertices. Since $L>2$, adding the
edge $x_{ij}y_{ij}$ gives a cycle on the same vertices, as in
\Fig{fig:terminal}. Thus $\ord Q-2T\le L$, as required.
\end{proof}

\section{A probabilistic construction of \texorpdfstring{$J$}{J}}\label{sec:aux}

In \Cons{con:aux} we specified the vertex set and degrees of
each $A_i$. We now choose the edges of the $A_i$, the set $M$
and the additional neighbours of the terminals so that $J$
satisfies both conditions of \Lem{lem:outside}.

\begin{lemma}\label{lem:aux}
\pdfbookmark[2]{Lemma \thetheorem. Existence of J}{bm-aux}%
Fix integers $r\ge2$ and $D>10r$. For every sufficiently large
$k$ and every $m\ge(1600r)^{Dk}$, there is a graph $J$ as in
\Cons{con:aux} satisfying both conditions of \Lem{lem:outside}.
\end{lemma}

In the \hyperlink{proof-aux}{proof of Lemma~\ref*{lem:aux}} we
first choose the $A_i$ and then add the terminals. At both stages
we exclude cycles of length at most $Dk$. Every non-backtracking
walk of length $Dk$ is then a path. We shall verify
\Lem{lem:outside}\textup{(ii)} by bounding the number of edges
of such a path that can have both ends in $\binom X2$ for a small
set $X$.

Throughout this section $r,D$ are fixed and $k\to\infty$.
All estimates are uniform in $m\ge(1600r)^{Dk}$.

\subsection{A switching argument}\label{sec:match}

We specify the edges of each $A_i$ by permuting the positions
in a sequence of vertices. By interchanging two images at a time,
we can eliminate short cycles without changing any vertex degrees.
We initially allow loops and parallel edges, counting a loop as
a cycle of length one and two parallel edges as a cycle of length
two.

\begin{construction}[The graphs $A_i$ from permutations]\label{con:match}
\pdfbookmark[3]{Construction \thetheorem. The graphs Ai from permutations}{bm-match-con}%
Let $r,D,k,m$ be as in \Lem{lem:aux}. For each $i\in[m]$ construct
$A_i$ on $\{ij:j\in[m]\setminus\{i\}\}$ as follows.
\begin{constructionitems}
\item Fix a sequence $u_1,\ldots,u_{16r(m-1)}$ of vertices of
$A_i$ in which each vertex occurs exactly $16r$ times.
\item Choose a permutation $\pi_i$ of the positions $1,\ldots,16r(m-1)$.
For each position $p$, add one edge with ends $u_p$ and $u_{\pi_i(p)}$.
Distinct positions give distinct edges even if their ends coincide.
\end{constructionitems}
Each position occurs once as $p$ and once as $\pi_i(p)$.
Thus each $A_i$ is $32r$-regular, counting a loop twice at its
vertex. The union of the $A_i$, with all edge multiplicities
retained, is $64r$-regular.
\end{construction}

In \Sec{sec:auxproof} we need to bound the probability that
prescribed edges occur together when the union of the $A_i$
has no cycle of length at most $Dk$. We first obtain such a
bound for prescribed values of the permutations $\pi_i$.

\begin{lemma}\label{lem:matches}
\pdfbookmark[3]{Lemma \thetheorem. Prescribed values of the permutations}{bm-matches}%
There is a tuple $(\pi_1,\ldots,\pi_m)$ in \Cons{con:match} for
which the union of the $A_i$ has no cycle of length at most $Dk$.
For a tuple chosen uniformly at random from all such tuples and
any $t\le8rm$ distinct prescribed equalities of the form
$\pi_i(p)=q$, we have
\begin{equation}\label{eq:switch}
  \Pr(\text{all $t$ equalities hold})
        \le\prod_{j=0}^{t-1}\frac{1}{15rm-j}.
\end{equation}
\end{lemma}
\begin{proof}
Fix a tuple of permutations and let $F$ be the union of the $A_i$.
For a fixed $i$, take distinct positions $p,p'$ in the sequence
of \Cons{con:match}. Write $x=u_p$, $x'=u_{p'}$, $y=u_{\pi_i(p)}$
and $y'=u_{\pi_i(p')}$.
A \termname{switching} interchanges $\pi_i(p)$ and $\pi_i(p')$,
leaving all other values unchanged. It replaces the edges
$xy,x'y'$ corresponding to $p,p'$ by $xy',x'y$.
We require every path in $F$ between $\{x,y\}$ and $\{x',y'\}$
to have length at least $Dk$.

For fixed $p$, this requirement excludes only
$O_r((64r)^{Dk})=o(m)$ choices of $p'$. Indeed, $F$ has maximum
degree $64r$, and an excluded edge $x'y'$ has an end at distance
less than $Dk$ from $x$ or $y$. Thus at least $15rm$ of the
$16r(m-1)$ positions are available for large $k$.

Suppose that $F$ has no cycle shorter than $\ell$, where
$1\le\ell\le Dk$. We claim that the switching creates no cycle
of length at most $\ell$. Let $F'$ be the graph obtained from $F$
by deleting just the two edges corresponding to $p,p'$.
If a new cycle contains a path in $F'$ between $\{x,y\}$ and
$\{x',y'\}$, it has length at least $Dk+1$. Otherwise it uses
both new edges and two paths in $F'$, one from $x$ to $y$ and
one from $x'$ to $y'$. Each path has length at least $\ell-1$,
since adding the corresponding deleted edge gives a cycle in $F$.
For a deleted loop the path has length zero and $\ell=1$.
The new cycle therefore has length at least $2\ell$.

Choose a tuple maximising the length of a shortest cycle in the
union and, subject to this, minimising the number of shortest
cycles. If a shortest cycle has length $\ell\le Dk$, apply the
switching to an edge of this cycle. This destroys the cycle and
creates none of length at most $\ell$, a contradiction.

We now count only tuples for which the union contains no cycle
of length at most $Dk$. If no tuple of permutations satisfies
the prescribed equalities, the probability in~\eqref{eq:switch}
is zero. Otherwise, order the equalities arbitrarily and let $N_j$
count the tuples satisfying the first $j$. Write the $(j+1)$st equality
as $\pi_i(p)=q$. In each tuple counted by $N_{j+1}$ there are at
least $15rm-j$ choices of $p'$ for a switching that preserves
the first $j$ equalities. By the claim with $\ell=Dk$, every
resulting tuple is counted by $N_j$.

Given the resulting tuple, we recover $p'$ as the unique position
now mapped to $q$ by $\pi_i$. Interchanging the images of $p$ and
$p'$ again recovers the original tuple. Hence
\[
  (15rm-j)N_{j+1}\le N_j.
\]
Iterating for $0\le j<t$ gives~\eqref{eq:switch}, since the
probability in question is $N_t/N_0$.
\end{proof}

\subsection{Choosing the graphs \texorpdfstring{$A_i$}{Ai}}\label{sec:auxproof}

Condition~\textup{(i)} of \Lem{lem:outside} concerns each $A_i$
separately. For \textup{(ii)} we need a bound in their union.
A path of length $Dk$ in $J$ containing at most two terminals has
at least $Dk-4$ edges in this union. If every vertex $ij$ on the
path satisfies $i,j\in X$, then $\binom X2$ spans all these edges.
The next lemma rules this out for small $X$.

\begin{lemma}\label{lem:union}
\pdfbookmark[3]{Lemma \thetheorem. The union of the regular graphs}{bm-union}%
Let $r,D,k,m$ be as in \Lem{lem:aux}. There is a choice of the
$A_i$ in \Cons{con:match} such that their union has no cycle of
length at most $Dk$ and the following hold.
\begin{enumerate}\setlength{\itemsep}{2pt}
\item[\textup{(i)}] For each $i$ and $Y\subseteq V(A_i)$ with
$|Y|\le(m-1)/2$, at least $r|Y|$ edges of $A_i$ join $Y$ to
$V(A_i)\setminus Y$.
\item[\textup{(ii)}] For every $X\subseteq[m]$ with
$|X|\le(D-5r)k$, the set $\binom X2$ spans fewer than $Dk-4$
edges in the union.
\end{enumerate}
\end{lemma}

\begin{proof}
Choose the tuple of permutations uniformly as in \Lem{lem:matches}.
We show that the probability that either assertion fails is $o(1)$.

\smallskip
\noindent
\textup{(i)}
Fix $i\in[m]$ and $Y\subseteq V(A_i)$ with $1\le v=|Y|\le(m-1)/2$.
In the sequence for $A_i$ in \Cons{con:match}, exactly $16rv$
positions $p$ satisfy $u_p\in Y$. Each such $p$ with
$u_{\pi_i(p)}\notin Y$ gives a distinct edge leaving $Y$.
Thus if fewer than $rv$ edges leave $Y$, there are at least
$15rv$ positions $p$ for which both $u_p$ and $u_{\pi_i(p)}$
lie in $Y$.

Choose $15rv$ of the $16rv$ positions $p$ with $u_p\in Y$
and assign them distinct images $q$ with $u_q\in Y$. Once
$j$ images have been specified, there are $16rv-j$ choices
for the next one. Since $15rv\le8rm$, we may apply~\eqref{eq:switch}.
Summing over $Y$, the chosen positions and their images bounds
the probability that \textup{(i)} fails for this $i$ and $v$ by
\[
\begin{aligned}
  \binom{m-1}{v}\binom{16rv}{rv}
  \prod_{j=0}^{15rv-1}\frac{16rv-j}{15rm-j}
  &\le \left[\mathrm e(16\mathrm e)^r(16/15)^{15r}
                    (v/m)^{15r-1}\right]^v\\
  &\le (v/m)^{4v}.
\end{aligned}
\]
The first inequality follows from $\binom ab\le(\mathrm e a/b)^b$
and $(16rv-j)/(15rm-j)\le16v/(15m)$. For the second we use
$v/m\le 1/2$ and $16\mathrm e^2(16/15)^{15}<2^{10}$.
The last bound is at most $m^{-2v}$ when $v\le\sqrt m$ and at
most $16^{-v}$ otherwise. Summing over $v$ and all $m$ choices
of $i$ gives $o(1)$.

\smallskip
\noindent
\textup{(ii)}
Fix $Dk-4$ distinct edges that could occur in the union. An edge
between $ij$ and $i\ell$ must belong to $A_i$, since $i$ is the
unique common index. For an equality $\pi_i(p)=q$ to give this
edge, the vertices $u_p$ and $u_q$ must be $ij$ and $i\ell$
in either order. Each occurs at $16r$ positions, so at most
$2(16r)^2$ equalities give this edge.
Distinct edges require distinct equalities. Since $Dk-4\le8rm$
for large $k$, every denominator in~\eqref{eq:switch} is at least
$7rm$. Summing over the choices of positions gives the following
bound on the probability that all $Dk-4$ edges occur.
\[
  \left(\frac{2(16r)^2}{7rm}\right)^{Dk-4}
  \le \left(\frac{80r}{m}\right)^{Dk-4}.
\]

It suffices to consider sets $X$ of size $(D-5r)k$, since every
smaller set is contained in one of this size. At most $(Dk)^3$
edges can have both ends in $\binom X2$, since each is specified
by three indices $i,j,\ell\in X$. Taking a union bound over $X$
and the choices of $Dk-4$ edges, we find that the probability
that \textup{(ii)} fails is at most
\[
  m^{(D-5r)k}\left(\frac{80r(Dk)^3}{m}\right)^{Dk-4}
   =m^{4-5rk}\bigl(80r(Dk)^3\bigr)^{Dk-4}=o(1).
\]
Indeed, the logarithm of this bound is at most
$-(5rk-4)\log m+O_{r,D}(k\log k)$, which tends to $-\infty$
since $\log m=\Omega(k)$. Thus both conditions hold with positive
probability for large $k$.
\end{proof}

\subsection{Completing the proof of \Thm{th:target}}\label{sec:complete}

To prove \Thm{th:target}, we first complete the construction
of $J$ in \Lem{lem:aux} and then choose $s$ to obtain the
required bound on the order of $G$.

It remains to add the terminals to the union of the $A_i$.
We choose their neighbours so that any path between terminals
at different pairs of $M$ has length greater than $Dk$. Then
a path of length $Dk$ contains at most two terminals, as required
for the application of \Lem{lem:union}\textup{(ii)}.

\begin{proof}[\normalfont\textbf{Proof of \Lem{lem:aux}.}]
\lateproof{aux}{Lemma \ref*{lem:aux}}Take the graphs $A_i$ given by
\Lem{lem:union} and set $J[U]=\bigcup_{i=1}^m A_i$, where
$U=\binom{[m]}2$. The absence of cycles of length one or two
makes each $A_i$ simple. By \Lem{lem:union}\textup{(i)}, the
graphs $A_i$ are connected and satisfy \Lem{lem:outside}\textup{(i)}.

First choose $k+1$ disjoint pairs for $M$. For each $ij\in M$
with $i<j$, choose $2r-2$ further pairs containing $i$. Throughout,
choose each new vertex of $U$ at distance greater than $Dk$ in
$J[U]$ from every vertex previously chosen. Since $J[U]$ is
$64r$-regular, this excludes $O_r(k(64r)^{Dk})=o(m)$ vertices
at each step. When choosing $M$, disjointness excludes a further
$O(km)$ of the $\binom m2$ candidates. In the second step there
are $m-1$ pairs containing the prescribed index.

For each $ij\in M$, add two terminals adjacent to $ij$. Divide
the $2r-2$ further vertices chosen for $ij$ into two sets of
size $r-1$ and join each terminal to all vertices of its own set.
The new edges form disjoint trees, one for each $ij\in M$.
A cycle through a terminal must therefore contain a subpath in
$J[U]$ between two distinct chosen vertices. The same holds for
a path joining terminals at different pairs in $M$. In either
case the subpath has length greater than $Dk$.

It follows that $J$ has no cycle of length at most $Dk$. Hence a
non-backtracking walk of length $Dk$ in $J$ is a path, since
a repeated vertex would give such a cycle. Its terminals, if any,
are at a single pair in $M$, so at least $Dk-4$ edges of the path
belong to $J[U]$. Let $X$ be the union of the vertices $ij\in U$
on the path, viewed as subsets of $[m]$. The set $\binom X2$
spans all these edges. Thus $|X|>(D-5r)k$ by
\Lem{lem:union}\textup{(ii)}, proving \Lem{lem:outside}\textup{(ii)}.
\end{proof}

We now choose $s$ so that $m$ satisfies the hypothesis of
\Lem{lem:aux} and $|V(G)|$ is at most exponential in $k$.

\begin{proof}[\normalfont\textbf{Proof of \Thm{th:target}.}]
\lateproof{target}{Theorem \ref*{th:target}}Fix $r\ge2$ and
choose an integer $D>10r$ sufficiently large for \Lem{lem:outside}.
For sufficiently large $k$, take $s=(1600r)^{Dk}$. Let $W$ be the
order of $B_{ij}$ in~\eqref{eq:copy} and put $m=1+(2k-\tfrac12)W$.
By \Lem{lem:orders}, $W$ is even and $W\ge s$. Hence $m$ is an
integer and $m\ge s$, so \Lem{lem:aux} gives a graph $J$ satisfying
both conditions of \Lem{lem:outside}.

Form $G$ from $J$ by \Cons{con:final}. By \Lem{lem:outside},
$G$ is $r$-connected. Since $D$ depends only on $r$, the bounds
$W=O_r(s)$ and $T=O_r(kW)$ give
\[
                |V(G)|=\binom m2 W+2(k+1)T\le \exp(C_r k)
\]
for some constant $C_r>0$. We have $m>2k$, and the sets
$V_{ij}$ partition $V(G)$ by \Lem{lem:assembly}.

Fix any $X\subseteq[m]$ of size $2k$. By \Lem{lem:count},
$G$ contains a path $P$ on $L+2T$ vertices and a cycle $C$
of length $L$, each disjoint from every $V_{ij}$ with $i,j\in X$.
By \Lem{lem:outside}, every path in $G$ has at most $L+2T$
vertices and every cycle in $G$ has length at most $L$.
Thus $P$ is a longest path in $G$ and $C$ is a longest cycle in $G$.
\end{proof}

\section{Concluding remarks}\label{sec:last}

For each fixed $r\ge2$, we have constructed arbitrarily large
$r$-connected graphs $G$ in which both $\lpt(G)$ and $\lct(G)$
are at least logarithmic in $n=|V(G)|$.

More precisely, every set of $k=\Theta_r(\log n)$ vertices is
disjoint from some longest path and some longest cycle. We note
two further properties of these graphs.
\begin{itemize}\setlength{\itemsep}{1pt}
\item Every longest path and every longest cycle omits only
$o(n/k)$ vertices.
\item Any $k$ longest paths have $n-o(n)$ vertices in common,
and so do any $k$ longest cycles.
\end{itemize}

To see this, recall from \Sec{sec:replace} that $G$ consists of
$\binom m2$ copies $B_{ij}$ of order $W$ and $2(k+1)$ graphs
$T_t$ of order $T$, together with the edges between them.
For $X\subseteq[m]$ of size $2k$, consider the longest cycle
$C_X$ constructed in \Sec{sec:optimum}. By \Tab{tab:count},
$C_X$ is disjoint from $\binom{2k}2$ copies $B_{ij}$ and
omits at most two vertices of each remaining copy. It is
also disjoint from every $T_t$. Thus
\[
 n-|V(C_X)|\le \binom{2k}2 W+2\binom m2+2(k+1)T
       =O_r(k^2W^2)=o(n/k).
\]
Here $m=\Theta(kW)$, $T=O_r(kW)$ and $n\ge\binom m2 W$, while
$W$ grows exponentially in $k$. Every longest cycle has the
same length as $C_X$, and every longest path has at least as
many vertices. The second assertion follows since the union of
$k$ sets of size $o(n/k)$ has size $o(n)$.

For $n\ge3$, let $P(n)$ be the maximum of $\lpt(G)$ over all
connected graphs $G$ on $n$ vertices and let $C(n)$ be the
maximum of $\lct(G)$ over all $2$-connected graphs $G$ on $n$
vertices. By \Thm{th:lower} with $r=2$, there is an absolute
constant $c>0$ such that $P(n)\ge c\log n$ and $C(n)\ge c\log n$
for infinitely many $n$. In the other direction, Norin, Steiner,
Thomass\'e and Wollan~\cite{NSTW} proved that $P(n)$ and $C(n)$
are each at most $\sqrt{8n}$, following earlier
work~\cite{KR,LMM,RS}. We have posted a proof of the improved
upper bound $\max\{P(n),C(n)\}\le n^{1/3+o(1)}$ in the first
author's GitHub repository
\href{https://github.com/dct-cell/graph-theory-results}{\texttt{dct-cell/graph-theory-results}}~\cite{WZ}.

We conjecture that the exponent $1/3$ can be replaced by
an arbitrarily small positive constant.

\begin{conjecture}\label{conj:subpolynomial}
\pdfbookmark[2]{Conjecture \thetheorem. Subpolynomial growth}{bm-subpoly}%
As $n\to\infty$, $P(n)=n^{o(1)}$ and $C(n)=n^{o(1)}$.
\end{conjecture}

\bigskip
\phantomsection
\addcontentsline{toc}{section}{Acknowledgements}
\noindent\textbf{Acknowledgements.} The second author would like to thank Jie Ma for bringing this problem to his attention and for valuable discussions.

\bigskip
\phantomsection
\addcontentsline{toc}{section}{Declaration of AI use}
\noindent\textbf{Declaration of AI use.} Under the authors' direction, GPT-6.3 Astra developed the construction and proof presented here. The same model generated the Lean~4 code accompanying the longer manuscript~\cite{WZ} and assisted in drafting and checking this paper. The authors have independently checked the construction and the proof. They take full responsibility for the content and correctness of this paper.

\end{document}